\documentclass[11pt,reqno]{amsart}
\usepackage{amsmath,amssymb,amsthm}
\usepackage[margin=1.1in]{geometry}
\usepackage[hypertexnames=false]{hyperref}
\hypersetup{hidelinks}
\usepackage{tikz}
\usetikzlibrary{arrows.meta,patterns,calc}
\tikzset{
  strand/.style={line width=0.8pt},
  over/.style={line width=0.8pt, preaction={draw, white, line width=4.5pt}},
  vb/.style={draw, rectangle, minimum width=0.9cm, minimum height=1.0cm, inner sep=1pt, font=\scriptsize, fill=white},
  hb/.style={draw, rectangle, minimum width=1.2cm, minimum height=0.6cm, inner sep=1pt, font=\scriptsize, fill=white},
  mrk/.style={pos=0.55, sloped, allow upside down, inner sep=0pt, outer sep=0pt},
}
\newcommand{\xP}[2]{\draw[strand] (#1,#2) -- ++(1,1); \draw[over] (#1,#2+1) -- ++(1,-1);}
\newcommand{\xN}[2]{\draw[strand] (#1,#2+1) -- ++(1,-1); \draw[over] (#1,#2) -- ++(1,1);}
\def\ytop{1.45}\def\ybot{-1.45}
\newcommand{\tgV}[3]{%
  \node[vb, minimum height=1.6cm] (#1v) at (#2,0) {$#3$};
  \draw[strand] (#1v.north west) -- (#1v.north west |- 0,\ytop) coordinate (#1tl);
  \draw[strand] (#1v.north east) -- (#1v.north east |- 0,\ytop) coordinate (#1tr);
  \draw[strand] (#1v.south west) -- (#1v.south west |- 0,\ybot) coordinate (#1bl);
  \draw[strand] (#1v.south east) -- (#1v.south east |- 0,\ybot) coordinate (#1br);}
\newcommand{\tgVH}[4]{%
  \node[vb] (#1v) at (#2,0.6) {$#3$};
  \node[hb] (#1h) at (#2,-0.75) {$#4$};
  \draw[strand] (#1v.south west) to[out=-90,in=90] (#1h.north west);
  \draw[strand] (#1v.south east) to[out=-90,in=90] (#1h.north east);
  \draw[strand] (#1v.north west) -- (#1v.north west |- 0,\ytop) coordinate (#1tl);
  \draw[strand] (#1v.north east) -- (#1v.north east |- 0,\ytop) coordinate (#1tr);
  \draw[strand] (#1h.south west) -- (#1h.south west |- 0,\ybot) coordinate (#1bl);
  \draw[strand] (#1h.south east) -- (#1h.south east |- 0,\ybot) coordinate (#1br);}
\newcommand{\tgVHV}[5]{%
  \node[vb] (#1v) at (#2,0.6) {$#3$};
  \node[hb] (#1h) at ($(#2,-0.75)+(-0.6,0)$) {$#4$};
  \node[vb, minimum height=0.6cm] (#1w) at ($(#2,-0.75)+(1.3,0)$) {$#5$};
  \draw[strand] (#1h.north east) to[out=40,in=140] (#1w.north west);
  \draw[strand] (#1h.south east) to[out=-40,in=-140] (#1w.south west);
  \draw[strand] (#1v.south west) to[out=-90,in=90] (#1h.north west);
  \draw[strand] (#1v.south east) to[out=-90,in=90] (#1w.north east);
  \draw[strand] (#1v.north west) -- (#1v.north west |- 0,\ytop) coordinate (#1tl);
  \draw[strand] (#1v.north east) -- (#1v.north east |- 0,\ytop) coordinate (#1tr);
  \draw[strand] (#1h.south west) -- (#1h.south west |- 0,\ybot) coordinate (#1bl);
  \draw[strand] (#1w.south east) -- (#1w.south east |- 0,\ybot) coordinate (#1br);}
\newcommand{\arrowtip}{\tikz\draw[-{Stealth[length=4pt]}, line width=0.8pt] (-1pt,0) -- (1pt,0);}
\newcommand{\oWE}[1]{\draw[strand] (#1tl) -- node[mrk]{\arrowtip} ++(0,-0.3); \draw[strand] ($(#1tr)+(0,-0.3)$) -- node[mrk]{\arrowtip} (#1tr);
  \draw[strand] (#1bl) -- node[mrk]{\arrowtip} ++(0,0.3); \draw[strand] ($(#1br)+(0,0.3)$) -- node[mrk]{\arrowtip} (#1br);}
\newcommand{\oNS}[1]{\draw[strand] (#1tl) -- node[mrk]{\arrowtip} ++(0,-0.3); \draw[strand] ($(#1tr)+(0,-0.3)$) -- node[mrk]{\arrowtip} (#1tr);
  \draw[strand] ($(#1bl)+(0,0.3)$) -- node[mrk]{\arrowtip} (#1bl); \draw[strand] (#1br) -- node[mrk]{\arrowtip} ++(0,0.3);}
\newcommand{\closure}[3]{%
  \foreach \a/\b in {#3} {
    \draw[strand, rounded corners=5pt] (\a tr) -- ++(0,0.28) -| (\b tl);
    \draw[strand, rounded corners=5pt] (\a br) -- ++(0,-0.28) -| (\b bl);}
  \draw[strand, rounded corners=6pt] (#1tl) -- ++(0,0.55) -| (#2tr);
  \draw[strand, rounded corners=6pt] (#1bl) -- ++(0,-0.55) -| (#2br);}

\newtheorem{theorem}{Theorem}[section]
\newtheorem{proposition}[theorem]{Proposition}
\newtheorem{lemma}[theorem]{Lemma}
\newtheorem{corollary}[theorem]{Corollary}
\newtheorem{conjecture}[theorem]{Conjecture}
\theoremstyle{definition}

\newtheorem{remark}[theorem]{Remark}
\newtheorem{example}[theorem]{Example}

\makeatletter
\def\tagform@#1{\maketag@@@{[\ignorespaces#1\unskip\@@italiccorr]}}
\makeatother

\newcommand{\Z}{\mathbb{Z}}
\newcommand{\Q}{\mathbb{Q}}
\newcommand{\nab}{\nabla}
\newcommand{\sgn}{\operatorname{sgn}}
\newcommand{\Hb}{\mathsf{H}}
\newcommand{\Vb}{\mathsf{V}}

\title{Montesinos knots admit no purely cosmetic surgeries}
\author{Julian Gibbons}
\date{December 24, 2026}

\begin{document}

\begin{abstract}
We prove that no non-trivial Montesinos knot admits a purely cosmetic pair of surgeries. Ichihara and Jong
reduced this to six twist families. We compute how the Conway coefficients $a_2,a_4$ and the
Jones derivatives $V_K'''(1),V_K''''(1)$ change under twisting, and the known obstructions then exclude every family except a
subfamily $\mathcal C$ of one. On $\mathcal C$ we show that the Ozsv\'ath--Szab\'o invariant $\tau(K)$ is non-zero, using a Murasugi sum decomposition of the
Seifert surface and Rudolph's characterization of quasipositive pretzel surfaces.
\end{abstract}

\maketitle

\section{Introduction}

Two Dehn surgeries $S^3_r(K)$ and $S^3_{r'}(K)$ on a knot $K\subset S^3$ along distinct slopes $r\ne r'$ in $\Q$ form a
\emph{purely cosmetic} pair if $S^3_r(K)\cong S^3_{r'}(K)$ by an orientation-preserving homeomorphism. (For non-trivial $K$ the slope $\infty$ cannot occur, since
$S^3_r(K)\not\cong S^3$ for $r\ne\infty$ \cite{GordonLuecke}.)

\begin{conjecture}[Purely cosmetic surgery conjecture {\cite[Problem 1.81(A)]{Kirby}}]
No non-trivial knot in $S^3$ admits a purely cosmetic pair of surgeries.
\end{conjecture}

Ni and Wu \cite{NiWu} showed that a purely cosmetic pair satisfies $r'=-r$ and $\tau(K)=0$, where $\tau$ is the
Ozsv\'ath--Szab\'o concordance invariant \cite{OSz4ball}. Hanselman
\cite{Hanselman} showed that $\{r,r'\}=\{\pm2\}$ or $\{\pm1/q\}$ and that $g(K)=2$ in the first case. Daemi,
Lidman and Miller Eismeier \cite{DLME} excluded the slopes $\pm1/q$ and showed that $\Delta_K=1$. The
conjecture is known for many classes of knots; see \cite{DLME,IJ,Brady} and the references there. 

A \emph{Montesinos knot} is a knot of the form $N(R_1+\dots+R_k)$, the numerator closure of a sum of rational tangles
$R_i\ne\infty$ (see Section~\ref{sec:boxes}). Ichihara and Jong \cite[Theorem 1.3]{IJ} showed that a Montesinos
counterexample must lie in one of six explicit families (o1)--(o5), (e1), recalled in Section~\ref{sec:families}. Brady
\cite[Corollary 1]{Brady} excluded (o5) and (e1) using the Alexander polynomial and derivatives of the Jones polynomial at $1$. We do not use this.

\begin{theorem}\label{thm:main}
No non-trivial Montesinos knot admits a purely cosmetic pair of surgeries.
\end{theorem}

The idea is that polynomial invariants exclude everything except one explicit two-parameter
subfamily $\mathcal C$, and $\tau$ excludes $\mathcal C$. Write
\begin{align*}
\nab_K(z)&=1+a_2z^2+a_4z^4+\cdots,\\
V_K(e^h)&=1-3a_2h^2-3Jh^3+j_4h^4+\cdots
\end{align*}
for the Conway and Jones polynomials of a knot $K$.
\begin{enumerate}
\item \emph{Twisting} (Sections~\ref{sec:boxes} and~\ref{sec:families}). The knots of each family differ only in the
  numbers of full twists in certain boxes of a diagram. The skein relations show how $a_2$, $a_4$, $J$ and $j_4$
  change when a twist is added. This expresses the invariants of each family through those of pretzel and two-bridge
  links.
\item \emph{Elimination} (Section~\ref{sec:elim}). A purely cosmetic pair forces $a_2=a_4=0$ (since $\Delta_K=1$),
  $J=0$ \cite{IchiharaWu} and $j_4=0$ \cite{Ito}. These equations have no admissible solutions in (o1), (o3), (o4),
  (o5) and (e1). In (o2) their solutions form the subfamily $\mathcal C$.
\item \emph{The subfamily $\mathcal C$} (Section~\ref{sec:tau}). Here we show $\tau(K)\neq0$, by comparing $K$ with a
  knot that bounds a quasipositive surface of genus two.
\end{enumerate}

In October 2026 OpenAI released a manuscript \cite{OpenAI}, produced by an internal model, that claims the
conjecture for all knots. It treats the remaining case of slopes $\pm2$ on a genus-two knot by a 144-page
instanton and nonabelian monopole cobordism argument, and at the time of writing it has not been refereed. If
correct, it implies Theorem~\ref{thm:main}. Our proof is independent of that work: beyond the
known obstructions of Section~\ref{sec:obstructions} and the reduction of Ichihara and Jong, it uses only the Conway and Jones polynomials and $\tau$. 

\subsection*{Conventions}
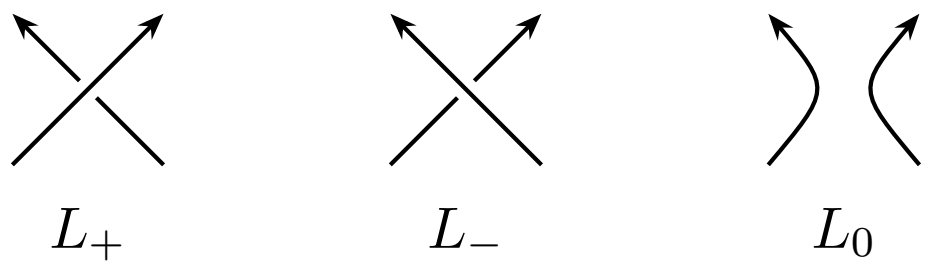
\begin{figure}[ht]
\centering
\begin{tikzpicture}[scale=1.0, >={Stealth[length=5pt]}]
  \draw[strand,->] (1,0) -- (0,1); \draw[over,->] (0,0) -- (1,1);
  \node[below] at (0.5,-0.15) {$L_+$};
  \begin{scope}[xshift=2.5cm]
  \draw[strand,->] (0,0) -- (1,1); \draw[over,->] (1,0) -- (0,1);
  \node[below] at (0.5,-0.15) {$L_-$};
  \end{scope}
  \begin{scope}[xshift=5cm]
  \draw[strand,->] (0,0) .. controls (0.42,0.5) .. (0,1);
  \draw[strand,->] (1,0) .. controls (0.58,0.5) .. (1,1);
  \node[below] at (0.5,-0.15) {$L_0$};
  \end{scope}
\end{tikzpicture}
\caption{A skein triple. The crossing of $L_+$ is positive, that of $L_-$ negative.}
\label{fig:skein}
\end{figure}

A \emph{skein triple} $(L_+,L_-,L_0)$ consists of three oriented links that agree outside a disk, inside which they
are as in Figure~\ref{fig:skein}. A crossing is \emph{positive} if it looks like the crossing of $L_+$ after a
rotation, and \emph{negative} if it looks like that of $L_-$; equivalently, it is positive if (direction of the
over-strand, direction of the under-strand) is a positively oriented basis of the plane. The \emph{oriented
resolution} of a crossing replaces $L_\pm$ by $L_0$.

$V_L(t)$ is the Jones polynomial of an oriented link $L$, normalised by $V_{\rm unknot}=1$ and the skein relation
$t^{-1}V_{L_+}-tV_{L_-}=(t^{1/2}-t^{-1/2})V_{L_0}$. $\nab_L(z)$ is the Conway polynomial,
$\nab_{L_+}-\nab_{L_-}=z\nab_{L_0}$. For $m>0$, $T(2,m)$ is the $(2,m)$ torus link with
parallel strands and $m$ positive crossings, and $T(2,-m)$ is its mirror image. For a knot $K$, $a_i(K)$ is the
coefficient of $z^i$ in $\nab_K(z)$ and $j_n(K)$ is the coefficient of $h^n$ in $V_K(e^h)$. We put $J=-j_3/3$; classically
$j_0=1$, $j_1=0$ and $j_2=-3a_2$ (see the proof of Lemma~\ref{lem:cc}).
The mirror image $mK$ of a knot $K$ has the same $\nab$ and $j_4$ as $K$, and $J$ and $\tau$ of the opposite sign.

\section{Obstructions}\label{sec:obstructions}

\begin{theorem}\label{thm:obstructions}
Let $K$ be a non-trivial knot admitting a purely cosmetic pair of surgeries. Then:
\begin{enumerate}
\item the slopes are $\pm2$, $g(K)=2$ and $\Delta_K=1$ \cite[Corollary 1.4]{DLME}, \cite[Theorem 2]{Hanselman};
\item $\tau(K)=0$ \cite[Theorem 1.2]{NiWu};
\item $V_K'''(1)=0$ \cite[Theorem 1.1]{IchiharaWu};
\item $j_4(K)=0$ \cite[Corollary 1.5(i), Lemma 2.1]{Ito}, \cite[Proposition 1]{Brady}.
\end{enumerate}
Consequently $a_2(K)=a_4(K)=0$ and $J(K)=j_4(K)=0$.
\end{theorem}

\begin{proof}
The items are the cited results; we only translate (3) and (4). By (1), $\nab_K=1$, so
$a_{2i}(K)=0$ for all $i\ge1$ and $j_2(K)=-3a_2(K)=0$. Put $t=e^h$, so that $\frac{d}{dh}=t\frac{d}{dt}$.
Differentiating $V_K(e^h)=\sum j_nh^n$ repeatedly at $h=0$ gives
\begin{align*}
j_1&=V_K'(1),\\
2j_2&=V_K''(1)+V_K'(1),\\
6j_3&=V_K'''(1)+3V_K''(1)+V_K'(1),\\
24j_4&=V_K''''(1)+6V_K'''(1)+7V_K''(1)+V_K'(1).
\end{align*}
Since $j_1=j_2=0$, the first two lines give $V_K'(1)=V_K''(1)=0$,
so (3) gives $j_3(K)=0$, that is, $J(K)=0$.

For (4), \cite[(3.2)]{Ito} at slope $2$, with $a_4=a_6=0$, gives $4j_4(K)=0$. Ito's variable for $V$ is the
inverse of ours, but $j_4$ is mirror invariant. By the last line above, $j_4(K)=0$ is equivalent to
$V_K''''(1)=0$, which Brady deduces from \cite{Ito}.
\end{proof}

\section{Twist boxes and pretzel links}\label{sec:boxes}

This section computes how $a_2$, $a_4$, $J$ and $j_4$ change under twisting, and their values on pretzel links. The
main results are Corollary~\ref{cor:box}, with its special cases \eqref{eq:Jzero} and \eqref{eq:jfour}, and
Proposition~\ref{prop:pretzel}, with its special case \eqref{eq:JP}.

Most of this section is standard. Lemma~\ref{lem:box} is the usual twisting formula; its $a_2$ case is used in
\cite{IJ}, and Brady \cite[Theorem 2]{Brady} gives the Jones analogue, which we do not need. Conway
polynomials of pretzel links are computed by Kim and Lee \cite{KimLee} and, for knots with odd columns, by Belousov
\cite[Theorem 1(3)]{Belousov}; their Jones polynomials by Landvoy \cite{Landvoy}. Ichihara and Jong work with the order-three invariant $w_3$, which equals $-J/4$.
The formula for $J$ in Corollary~\ref{cor:box}(2) is \cite[Lemma 2.6]{IJ} with $n$ replaced by $-n$, and \cite[Appendix]{IJ} computes
$a_2$ and $w_3$ for three-column pretzel knots and for (o1), (o3), (o4), (o5) and (e1). Conventions differ between the
sources and exact signs matter, so we derive what we need. The formula for $\mu$ in Corollary~\ref{cor:links} is
due to Murakami \cite{Murakami} (see \cite[proof of Lemma 2.2]{IchiharaWu}, whose sign conventions agree with ours). The
lowest-order parts of Lemma~\ref{lem:cc} are classical; we do not know a reference for the rest.

\subsection{Antiparallel twist boxes}
\begin{figure}[ht]
\centering
\begin{tikzpicture}[scale=0.6, >={Stealth[length=5pt]}]
  \xP{0}{2}\xP{0}{1}\xP{0}{0}
  \draw[strand,->] (0,3.7) -- (0,3.02);  \draw[strand,->] (1,3) -- (1,3.7);
  \draw[strand,->] (0,-0.7) -- (0,-0.02);  \draw[strand,->] (1,0) -- (1,-0.7);
  \draw[dashed, gray] (-0.3,-0.15) rectangle (1.3,3.15);
  \node[below] at (0.5,-0.8) {$\Vb_3=1/3$};
  \begin{scope}[xshift=3.5cm, yshift=1cm]
  \xN{0}{0}\xN{1}{0}\xN{2}{0}
  \draw[strand,->] (-0.7,1) -- (-0.02,1);  \draw[strand,->] (0,0) -- (-0.7,0);
  \draw[strand,->] (3.7,1) -- (3.02,1);   \draw[strand,->] (3,0) -- (3.7,0);
  \draw[dashed, gray] (-0.15,-0.3) rectangle (3.15,1.3);
  \node[below] at (1.5,-1.8) {$\Hb_3=-3$};
  \end{scope}
  \begin{scope}[xshift=10.5cm, yshift=1cm]
  \xP{0}{0}
  \node[below] at (0.5,-1.8) {$1$};
  \end{scope}
  \begin{scope}[xshift=13cm, yshift=1cm]
  \xN{0}{0}
  \node[below] at (0.5,-1.8) {$-1$};
  \end{scope}
\end{tikzpicture}
\caption{The twist boxes $\Vb_3$ and $\Hb_3$, each with an antiparallel orientation, and the tangles $1$ and
$-1$. All crossings of the two
boxes are positive (Lemma~\ref{lem:twistsign}).}
\label{fig:boxes}
\end{figure}
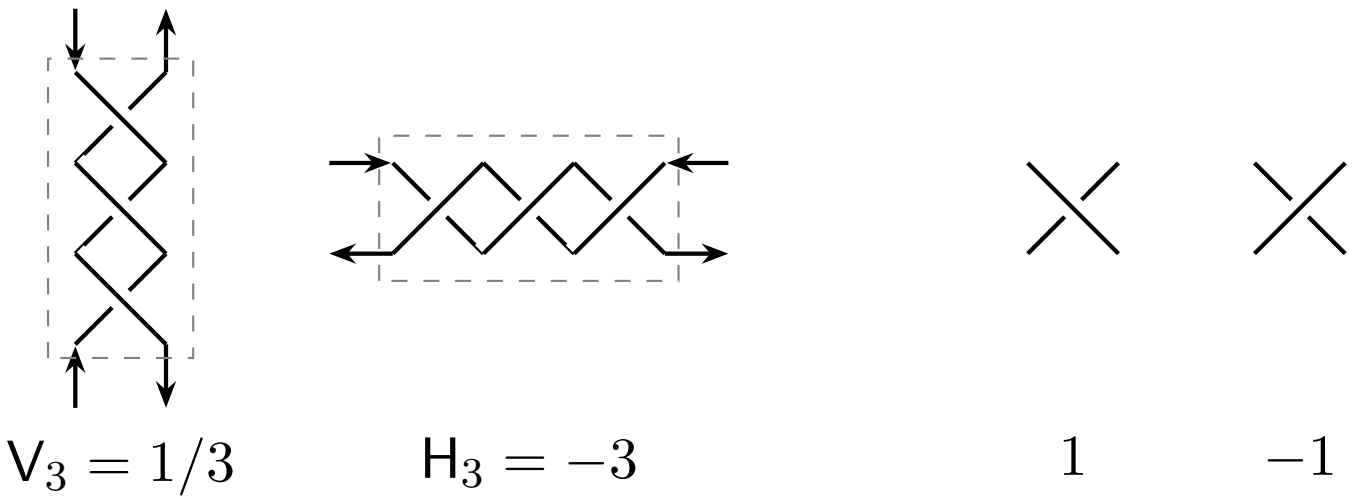

A \emph{twist box} is a disk in a diagram that meets the link in two arcs (\emph{strands}) twisting around each
other, with endpoints at the four corners NW, NE, SW, SE. In a \emph{vertical} box $\Vb_m$ the $|m|$ crossings are
stacked in a column, and each strand has one endpoint at the top (NW or NE) and one at the bottom (SW or SE). In a
\emph{horizontal} box $\Hb_m$ the crossings lie in a row, and each strand has one endpoint on the left (NW or SW)
and one on the right (NE or SE). As rational tangles, $\Vb_m=1/m$ and $\Hb_m=-m$ (Conway fractions); in particular
$\Vb_0=\infty$ (two vertical arcs) and $\Hb_0=0$ (two horizontal arcs). For $m>0$ the
crossings of $\Vb_m$ are copies of the tangle $1$, whose over-strand runs from NW to SE, and those of $\Hb_m$ are
copies of the tangle $-1$, whose over-strand runs from SW to NE; for $m<0$ these are exchanged (Figure~\ref{fig:boxes}). The
picture of the tangle $1$ fixes the mirror convention, which plays no role in the obstructions.

Now let the link be oriented. A vertical box is \emph{antiparallel} if one strand traverses it downwards (from its
top endpoint to its bottom endpoint) and the other upwards, and \emph{parallel} if both traverse it in the same
vertical direction. A horizontal box is \emph{antiparallel} if one strand traverses it from left to right and the
other from right to left, and \emph{parallel} otherwise.

\begin{lemma}\label{lem:twistsign}
Every crossing of an antiparallel box $\Vb_m$ or $\Hb_m$ has sign $\sgn(m)$. Every crossing of a parallel
horizontal box $\Hb_m$ has sign $-\sgn(m)$.
\end{lemma}

\begin{proof}
Reversing one strand of a crossing changes its sign. Let $m>0$; the case $m<0$ is the mirror image. In an
antiparallel $\Vb_m$ each crossing is a copy of the tangle $1$ traversed NW$\to$SE and SW$\to$NE, and in
an antiparallel $\Hb_m$ a copy of the tangle $-1$ traversed NW$\to$SE and NE$\to$SW, up to reversing both strands; all are
positive. A parallel
horizontal box differs from an antiparallel one by reversing one strand.
\end{proof}

\begin{lemma}[Box skein]\label{lem:box}
Let $L^{(n)}$ ($n\in\Z$) be oriented links that agree outside an antiparallel twist box, which is $\Vb_{2n+\epsilon}$ for
all $n$ or $\Hb_{2n+\epsilon}$ for all $n$, with $\epsilon\in\{0,1\}$ fixed. Let $L$, the \emph{resolution}, be the link
obtained by replacing the box by the tangle $0$ if it is vertical, and by $\infty$ if it is horizontal. Then for every
$n$, $(L^{(n)},L^{(n-1)},L)$ is a skein triple $(L_+,L_-,L_0)$ up to isotopy, and
\[
\nab_{L^{(n)}}=\nab_{L^{(0)}}+nz\,\nab_L .
\]
For a family of knots we write $K_n=L^{(n)}$.
\end{lemma}

\begin{proof}
In an antiparallel box the oriented resolution of any crossing cuts the twisted band formed by the two strands:
since the strands are antiparallel, the smoothing joins the two top (resp.\ left) ends.
The remaining crossings become kinks and are removed by Reidemeister I moves. This leaves $0$ or $\infty$ as
stated. For every $n$, a suitable crossing of $L^{(n)}$ or of $L^{(n-1)}$ gives a triple
$(L_+,L_-,L_0)=(L^{(n)},L^{(n-1)},L)$: by Lemma~\ref{lem:twistsign}, we can change a
positive crossing of $L^{(n)}$ if $2n+\epsilon>0$, and a negative crossing of $L^{(n-1)}$ otherwise. Hence $\nab_{L^{(n)}}-\nab_{L^{(n-1)}}=z\nab_L$, and the formula follows by
summation.
\end{proof}

We use the following tangle identities. Here $N$ is the numerator closure (join NW to NE and SW to SE), $*$ is vertical stacking ($T_1*T_2$
places $T_1$ above $T_2$) and $+$ is horizontal juxtaposition. For all tangles $T,T'$,
\begin{align*}
T*\infty&=\infty*T=T,\\
T+0&=0+T=T,\\
\Vb_x*0&=0,\\
\Hb_y+\infty&=\infty,\\
N(\infty+T+T')&=N(\infty+T)\#N(\infty+T').
\end{align*}
The third and fourth say that a vertical box capped below, or a horizontal box capped on the right, untwists. The
last holds since a circle enclosing $T$ and the right arc of $\infty$ meets the link in two points.

As above, we identify a rational tangle $T$ with its Conway fraction in $\Q\cup\{\infty\}$. Thus $1/T$ denotes the
reciprocal of the fraction of $T$, with $1/0=\infty$ and $1/\infty=0$. If $T$ is rational, then so are $\Hb_y+T$ and
$\Vb_x*T$, with fractions
\begin{align*}
\Hb_y+T&=T-y,\\
1/(\Vb_x*T)&=x+1/T.
\end{align*}
For example, $\Vb_x*\Hb_y$ has fraction $y/(xy-1)$.

\subsection{Pretzel links}
Let $k\ge0$ and let $x=(x_1,\dots,x_k)\in\Z^k$ have entries of the same parity. The \emph{pretzel link}
\[
P(x)=P(x_1,\dots,x_k)=N(\Vb_{x_1}+\dots+\Vb_{x_k})
\]
is the numerator closure of $k$ vertical twist boxes (\emph{columns}) placed side by side, the $i$-th being
$\Vb_{x_i}$. For example $P(x_1)$ is an unknot, $P(x_1,x_2)$ is a two-component two-bridge link, and
$P(x_1,x_2,x_3)$ with odd entries is a three-column pretzel knot.

The \emph{pretzel surface} of $P(x)$ consists of two disks,
one above and one below, joined by $k$ vertical bands, the $i$-th with $x_i$ half twists. Because all $x_i$ have
the same parity, this surface is orientable. The \emph{pretzel orientation} of $P(x)$ is its boundary orientation; in
it every column is antiparallel. Conversely, if $k\ge1$ and every column is antiparallel, then the arcs along the top force all
columns to have the same pattern, so the orientation is the pretzel orientation up to global reversal, which changes
none of the invariants we use. For example, $P(1,1,1)$ is the
right-handed trefoil, since by Lemma~\ref{lem:twistsign} its three crossings are positive.

For $k=0$, $P(\,)=N(0)$ is the $2$-component unlink, and for $k\ge1$, $P(0,\dots,0)$ is the $k$-component unlink. Adjacent
columns $1$ and $-1$ cancel, so for odd $x_i$
\[
P(x_1,\dots,x_k,-1,1)=P(x_1,\dots,x_k).
\]
Write $\hat x_i$ for the tuple $x$ with the entry $x_i$ deleted, so that deleting the $i$-th column of $P(x)$ gives
$P(\hat x_i)$. For a tuple $x$ we write $E_j(x)$ for the $j$-th elementary symmetric polynomial in its entries, with $E_0(x)=1$ and
$E_j(x)=0$ for $j<0$.

\subsection{Crossing changes at \texorpdfstring{$t=1$}{t=1}}\label{sec:cc}
Put $t=e^h$. For a two-component link $L$ let $\lambda(L)$ be its linking number, and write
\begin{align*}
\nab_L&=\lambda(L)z+a_3(L)z^3+\cdots,\\
V_L(e^h)&=\sum_{n\ge0}\ell_n(L)h^n,\\
\mu(L)&=-\tfrac13\big(\ell_2(L)+\tfrac14\big),\\
\nu(L)&=\ell_3(L)+\tfrac{11}8\lambda(L).
\end{align*}
The constants are chosen so that Lemma~\ref{lem:cc}(1) has no correction terms. Classically $\ell_0=-2$ and
$\ell_1=-3\lambda$, so
\begin{equation}\label{eq:VL}\tag{${*}$}
V_L(e^h)=-2-3\lambda h-\big(3\mu+\tfrac14\big)h^2+\big(\nu-\tfrac{11}8\lambda\big)h^3+O(h^4),
\end{equation}
and for a knot $K$,
\begin{equation}\label{eq:VK}\tag{${*}{*}$}
V_K(e^h)=1-3a_2h^2-3Jh^3+j_4h^4+O(h^5).
\end{equation}

\begin{lemma}\label{lem:cc}
Let $(L_+,L_-,L_0)$ be a skein triple.
\begin{enumerate}
\item If $L_\pm=K_\pm$ are knots, so that $L=L_0$ has two components, then
\begin{align*}
a_2(K_+)-a_2(K_-)&=\lambda(L),\\
a_4(K_+)-a_4(K_-)&=a_3(L),\\
J(K_+)-J(K_-)&=a_2(K_+)+a_2(K_-)+\mu(L),\\
j_4(K_+)-j_4(K_-)&=-3\big(J(K_+)+J(K_-)\big)+\nu(L).
\end{align*}
\item If $L_\pm$ have two components and the crossing is between them, so that $K=L_0$ is a knot, then
$\lambda(L_+)-\lambda(L_-)=1$, $a_3(L_+)-a_3(L_-)=a_2(K)$, and
\begin{align*}
\mu(L_+)-\mu(L_-)&=\lambda(L_+)+\lambda(L_-),\\
\nu(L_+)-\nu(L_-)&=-3\big(\mu(L_+)+\mu(L_-)\big)+\tfrac74-3a_2(K).
\end{align*}
\end{enumerate}
\end{lemma}

\begin{proof}
All formulas come from comparing coefficients in the skein relations. The Conway statements are the
coefficients of $\nab_{L_+}-\nab_{L_-}=z\nab_{L_0}$. At $t=e^h$ the Jones skein relation reads
\begin{align}
e^{-h}V_{L_+}(e^h)-e^{h}V_{L_-}(e^h)&=2\sinh(h/2)\,V_{L_0}(e^h),\label{eq:skeinh}\tag{${*}{*}{*}$}\\
2\sinh(h/2)&=h+\tfrac1{24}h^3+O(h^5).\notag
\end{align}

We first check the classical terms of \eqref{eq:VL} and \eqref{eq:VK} \cite{Murakami}. By the $h^0$ terms of
\eqref{eq:skeinh}, $V(1)$ is unchanged by crossing changes, so it has the same value as for the unlink: $1$ for knots and $-2$ for two-component links. Then
the $h^1$ terms show that $j_1$ is unchanged by crossing changes of knots, so $j_1=0$, and that $\ell_1(L_+)-\ell_1(L_-)=-3$
for a crossing between two components. For a split link, $V_L=-(t^{1/2}+t^{-1/2})V_{L_1}V_{L_2}$ gives $\ell_1=0$; so $\ell_1=-3\lambda$. Finally, the $h^2$ terms give
$j_2(K_+)-j_2(K_-)=-3\lambda(L_0)=-3\big(a_2(K_+)-a_2(K_-)\big)$, so $j_2=-3a_2$.

(1) Insert \eqref{eq:VK} for $K_\pm$ and \eqref{eq:VL} for $L$ in \eqref{eq:skeinh}. Writing $a_2^\pm=a_2(K_\pm)$ and so on, the coefficients of $h^3$ and $h^4$ give
\begin{align*}
-3(J^+-J^-)+3(a_2^++a_2^-)&=-3\mu(L),\\
j_4^+-j_4^-+3(J^++J^-)-\tfrac32(a_2^+-a_2^-)&=\nu(L)-\tfrac32\lambda(L),
\end{align*}
which, as $a_2^+-a_2^-=\lambda(L)$, are the last two formulas of (1).

(2) Insert \eqref{eq:VL} for $L_\pm$ and \eqref{eq:VK} for $K$ in \eqref{eq:skeinh}. Writing $\lambda_\pm=\lambda(L_\pm)$ and so on, the coefficients of $h^2$ and $h^3$ give
\begin{align*}
-3(\mu_+-\mu_-)+3(\lambda_++\lambda_-)&=0,\\
\nu_+-\nu_--\tfrac{23}8(\lambda_+-\lambda_-)+3(\mu_++\mu_-)+\tfrac98&=-3a_2(K),
\end{align*}
which, as $\lambda_+-\lambda_-=1$, are the last two formulas of (2).
\end{proof}

\begin{corollary}\label{cor:links}
Let $L$ be a two-component link with components $L_1,L_2$. Then
\[
\mu(L)=\lambda(L)^2-2\big(a_2(L_1)+a_2(L_2)\big).
\]
If $L_1$ and $L_2$ are unknots, then also
\[
\nu(L)=-2\lambda(L)^3+\tfrac34\lambda(L)-3a_3(L).
\]
\end{corollary}

\begin{proof}
We induct on the number of crossing changes between $L_1$ and $L_2$ needed to make $L$ split. Such crossing
changes do not alter $L_1$ and $L_2$, so the terms $a_2(L_i)$ stay fixed.

\emph{Split links.} If $L=L_1\sqcup L_2$, then $\nab_L=0$, so $\lambda=a_3=0$, and $V_L=\delta V_{L_1}V_{L_2}$, where
$\delta=-(t^{1/2}+t^{-1/2})$ is the Jones polynomial of the $2$-component unlink, so
$\delta(e^h)=-2\cosh(h/2)=-2-\tfrac14h^2+O(h^4)$. Inserting \eqref{eq:VK} for $L_1,L_2$ and comparing the
coefficients of $h^2$ and $h^3$ with \eqref{eq:VL} gives
\begin{align*}
-3\mu(L)-\tfrac14&=-\tfrac14+6\big(a_2(L_1)+a_2(L_2)\big),\\
\nu(L)&=6\big(J(L_1)+J(L_2)\big).
\end{align*}
So $\mu=-2(a_2(L_1)+a_2(L_2))$, and $\nu=0$ when $L_1,L_2$ are unknots. These are the claimed values at $\lambda=a_3=0$.

\emph{Crossing changes.} Let $L_\pm$ differ at a crossing between $L_1$ and $L_2$, with resolution the knot $K$.
It suffices to show that each side of each formula changes by the same amount from $L_-$ to $L_+$. By
Lemma~\ref{lem:cc}(2), $\lambda_+-\lambda_-=1$, so
\[
\lambda_+^2-\lambda_-^2=(\lambda_+-\lambda_-)(\lambda_++\lambda_-)=\lambda_++\lambda_-=\mu_+-\mu_-,
\]
which proves the first formula. If the components are unknots, the first formula gives $\mu=\lambda^2$ for every link
in the sequence, and Lemma~\ref{lem:cc}(2) gives $\nu_+-\nu_-=-3(\lambda_+^2+\lambda_-^2)+\tfrac74-3a_2(K)$.
On the other side, $a_3(L_+)-a_3(L_-)=a_2(K)$, again by Lemma~\ref{lem:cc}(2), and $\lambda_+^3-\lambda_-^3=\lambda_+^2+\lambda_+\lambda_-+\lambda_-^2$
with $2\lambda_+\lambda_-=\lambda_+^2+\lambda_-^2-1$, so
\[
\big(-2\lambda_+^3+\tfrac34\lambda_+\big)-\big(-2\lambda_-^3+\tfrac34\lambda_-\big)-3a_2(K)
=-3(\lambda_+^2+\lambda_-^2)+1+\tfrac34-3a_2(K),
\]
which is the same.
\end{proof}

\begin{corollary}\label{cor:box}
\begin{enumerate}
\item Let $K_n$ ($n\in\Z$) be knots as in Lemma~\ref{lem:box}, with resolution $L$. Write $\alpha=a_2(K_0)$,
$\lambda=\lambda(L)$, $\mu=\mu(L)$ and $\nu=\nu(L)$. Then for all $n\in\Z$
\begin{align*}
a_2(K_n)&=\alpha+n\lambda,\\
a_4(K_n)&=a_4(K_0)+n\,a_3(L),\\
J(K_n)&=J(K_0)+n(2\alpha+\mu)+n^2\lambda,\\
j_4(K_n)&=j_4(K_0)+n\big(\nu-\lambda-6J(K_0)\big)-3n^2(2\alpha+\mu)-2n^3\lambda.
\end{align*}
In particular, if $a_2(K_n)=0$ then $J(K_n)=J(K_0)+n(\mu-n\lambda)$.
\item Suppose in addition that the components of $L$ are unknots, and put
\[
\Phi(x,y)=xy(2x^2+3xy+2y^2).
\]
Then
\begin{align*}
J(K_n)&=J(K_0)+2n\alpha+n\lambda(n+\lambda),\\
j_4(K_n)&=j_4(K_0)-6n\big(J(K_0)+n\alpha\big)-3n\,a_3(L)-\Phi(n,\lambda)-\tfrac14n\lambda.
\end{align*}
If moreover $a_2(K_n)=0$, then
\begin{equation}\label{eq:Jzero}\tag{$\dagger$}
J(K_n)=J(K_0)+n\lambda(\lambda-n),
\end{equation}
and if $a_2(K_n)=J(K_n)=0$, then
\begin{equation}\label{eq:jfour}\tag{$\ddagger$}
j_4(K_n)=j_4(K_0)-3n\,a_3(L)+\Phi(-n,\lambda)-\tfrac14n\lambda.
\end{equation}
\item Let $L^{(n)}$ ($n\in\Z$) be two-component links as in Lemma~\ref{lem:box} whose resolution $K$ is a knot. Then
\begin{align*}
\lambda(L^{(n)})&=\lambda(L^{(0)})+n,\\
a_3(L^{(n)})&=a_3(L^{(0)})+n\,a_2(K),
\end{align*}
and the components of $L^{(n)}$ are those of $L^{(0)}$.
\end{enumerate}
\end{corollary}

\begin{proof}
(1) The formulas for $a_2$ and $a_4$ are the coefficients of $z^2$ and $z^4$ in the Conway formula of
Lemma~\ref{lem:box}. By that lemma $(K_m,K_{m-1},L)$ is a skein triple for every $m$, so Lemma~\ref{lem:cc}(1) and
$a_2(K_m)=\alpha+m\lambda$ give
\begin{align*}
J(K_m)-J(K_{m-1})&=2\alpha+\mu+(2m-1)\lambda,\\
j_4(K_m)-j_4(K_{m-1})&=\nu-3\big(J(K_m)+J(K_{m-1})\big).
\end{align*}
We sum over $m$ from $1$ to $n$ (for $n<0$, read $\sum_{m=1}^n$ as $-\sum_{m=n+1}^0$). For all $n\in\Z$
\begin{align*}
\sum_{m=1}^n(2m-1)&=n^2,\\
\sum_{m=1}^n(2m^2-2m+1)&=\tfrac13(2n^3+n).
\end{align*}
The first sum gives the formula for $J$. It follows that
\[
J(K_m)+J(K_{m-1})=2J(K_0)+(2m-1)(2\alpha+\mu)+(2m^2-2m+1)\lambda,
\]
and the two sums give the formula for $j_4$. If $a_2(K_n)=0$, then $\alpha=-n\lambda$, which gives the last claim.

(2) By Corollary~\ref{cor:links}, $\mu=\lambda^2$ and $\nu=-2\lambda^3+\frac34\lambda-3a_3(L)$. Inserting these in (1)
gives the first two formulas. If $a_2(K_n)=0$, then $\alpha=-n\lambda$, and the first formula becomes
\eqref{eq:Jzero}. If also $J(K_n)=0$, then \eqref{eq:Jzero} gives $J(K_0)+n\alpha=-n\lambda^2$, and
\eqref{eq:jfour} follows from
\[
6n^2\lambda^2-\Phi(n,\lambda)=\Phi(-n,\lambda).
\]

(3) The formulas are the coefficients of $z$ and $z^3$ in $\nab_{L^{(n)}}=\nab_{L^{(0)}}+nz\nab_K$. Resolving a
crossing of the box gives a knot, so the crossings of the box are between the two components, and changing them does
not change the components.
\end{proof}

\subsection{Invariants of pretzel links}

\begin{proposition}\label{prop:pretzel}
Let $x=(x_1,\dots,x_k)$, $k\ge1$, have entries of the same parity, give $P(x)$ the pretzel orientation, and write
$E_j=E_j(x)$.
\begin{enumerate}
\item If all $x_i$ are even, then $\nab_{P(x)}=2^{1-k}E_{k-1}z^{k-1}$.
\item If all $x_i$ are odd, then
\[
\nab_{P(x)}=\sum_{i\ge0}E_{k-1-2i}\big(\tfrac z2\big)^{k-1-2i}\big(1+\tfrac{z^2}4\big)^i .
\]
\item Let all $x_i$ be odd. If $k$ is even, $P(x)$ is a two-component link with unknotted components. If $k$ is odd,
$P(x)$ is a knot, and
\[
J=\tfrac18\big(E_1E_2+(k-1)E_1+E_3\big);
\]
if moreover $k=3$, then
\[
j_4=-2E_1J+a_2\big(\tfrac12E_1^2+a_2-\tfrac34\big).
\]
\end{enumerate}
For $k=0$, $P(\,)$ is the $2$-component unlink and $\nab_{P(\,)}=0$; we then read the right-hand sides of (1) and (2) as $0$.
\end{proposition}

\begin{proof}
Fix $i$, and let $x'$ be $x$ with $x_i$ replaced by $x_i+2$. Then
\begin{align*}
E_j(x)&=x_iE_{j-1}(\hat x_i)+E_j(\hat x_i),\\
E_j(x')&=E_j(x)+2E_{j-1}(\hat x_i).
\end{align*}
With the same pattern of column orientations, $P(x)$ and $P(x')$ agree outside the $i$-th column, which is
antiparallel. Resolving one of its crossings replaces it by the tangle $0$, which deletes it, and the other columns
stay antiparallel, so the result is $P(\hat x_i)$ with its pretzel orientation. Hence $(P(x'),P(x),P(\hat x_i))$ is a
skein triple by Lemma~\ref{lem:box}.

Steps from $x$ to $x'$ and back join any two tuples of the same length and parity. So it suffices to check each
formula at one base tuple of each length, and to check that both sides change by the same amount from $x$ to $x'$. For
(1) and (2) we do this by induction on $k$, starting from $k=0$; for (3) we use (2). The base tuple is $(0,\dots,0)$ in (1), and
$x^\circ=(1,-1,1,-1,\dots)$ in (2) and (3). Since adjacent columns $1,-1$ cancel, $P(x^\circ)$ is the unknot for odd
$k$ and the $2$-component unlink for even $k$.

(1) If $k=1$, then $P(0)$ is the unknot and both sides are $1$. If $k\ge2$, then $P(0,\dots,0)$ is an unlink with at
least two components and both sides are $0$. From $x$ to $x'$, $\nab$ changes by
$z\nab_{P(\hat x_i)}=2^{2-k}E_{k-2}(\hat x_i)z^{k-1}$, and so does the right-hand side.

(2) Let $\Psi(x)$ be the right-hand side. Since $E_j(x')-E_j(x)=2E_{j-1}(\hat x_i)$, we have
$\Psi(x')-\Psi(x)=z\Psi(\hat x_i)$, as for $\nab$. It remains to show that $\Psi(x^\circ)=0$ for even $k$ and
$\Psi(x^\circ)=1$ for odd $k$. Recall that $\prod_i(1+x_iy)=\sum_jE_j(x)y^j$. If $k=2m$, then $\prod_i(1+x^\circ_iy)=(1-y^2)^m$, so $E_j(x^\circ)=0$ for all odd $j$
and $\Psi(x^\circ)=0$. If $k=2m+1$, then $\prod_i(1+x^\circ_iy)=(1+y)(1-y^2)^m$, so
$E_{2j}(x^\circ)=(-1)^j\binom mj$, and by the binomial theorem
\[
\Psi(x^\circ)=\sum_{i=0}^m\binom mi\big(-\tfrac{z^2}4\big)^{m-i}\big(1+\tfrac{z^2}4\big)^i=1.
\]

(3) Each odd column joins NW to SE and SW to NE, so a component of $P(x)$ runs alternately down and up successive
columns. If $k$ is even, it closes up after one pass through the columns. So $P(x)$ has two components, each using one
strand of every column; neither crosses itself, so both are unknots. If $k$ is odd, it closes up only after a second
pass, so $P(x)$ is a knot.

Let $k$ be odd. At $x^\circ$ the knot is the unknot, $E_1=1$ and $E_2=E_3=-\frac12(k-1)$, so both formulas give $0$.
From $x$ to $x'$ we apply Lemma~\ref{lem:cc}(1) and Corollary~\ref{cor:links} with resolution $P(\hat x_i)$, which has
unknotted components and, by (2), $\lambda(P(\hat x_i))=\frac12E_1(\hat x_i)$.
Put
\begin{align*}
y&=x_i+1,\\
\lambda&=\tfrac12E_1(\hat x_i),\\
A&=a_2(P(x))+a_2(P(x')).
\end{align*}
At $x$ and $x'$ respectively, $E_1=2\lambda+y\mp1$ and $E_2=2\lambda(y\mp1)+E_2(\hat x_i)$. By (2),
$a_2=\frac18(2E_2+k-1)$, so
\[
A=\lambda y+\tfrac12E_2(\hat x_i)+\tfrac14(k-1).
\]
Both sides of the formula for $J$ change by $A+\lambda^2$.

Let $k=3$, so that $E_3=(y\mp1)E_2(\hat x_i)$. The formula for $J$ gives
\[
J(P(x))+J(P(x'))=(\lambda+y)A+\lambda-\tfrac12\lambda y^2 .
\]
Call this sum $S$. By (2), $a_3(P(\hat x_i))=0$, so $j_4$ changes by $-3S-2\lambda^3+\frac34\lambda$. Since $E_1$, $J$ and
$a_2$ change by $2$, $A+\lambda^2$ and $\lambda$, the right-hand side changes by
\[
-2(2\lambda+y)(A+\lambda^2)-2S+\tfrac12\lambda\big((2\lambda+y)^2+1\big)+(2\lambda+y)A+\lambda A-\tfrac34\lambda .
\]
The two agree by the formula for $S$.
\end{proof}

Reading off coefficients from (2): for odd entries $\nab_{P(x)}$ has degree at most $k-1$; for even $k$,
$\lambda=\frac12E_1$, and $a_3=\frac18(E_1+E_3)$ if $k=4$; for odd $k$, $a_2=\frac18(2E_2+k-1)$, and
$a_4=\frac1{16}(E_2+E_4+1)$ if $k=5$. In particular, for odd $x_1,x_2,x_3$,
\begin{align*}
\nab_{P(x_1,x_2,x_3)}&=1+\tfrac14(x_1x_2+x_2x_3+x_3x_1+1)z^2,\\
\nab_{P(x_1,x_2)}&=\tfrac12(x_1+x_2)z ,
\end{align*}
and a three-column pretzel knot $P$ with $a_2(P)=0$ has $E_2=-1$, so $8J(P)=E_1+E_3=1+E_1+E_2+E_3$, that is,
\begin{equation}\label{eq:JP}\tag{$\dagger\dagger$}
J(P(x_1,x_2,x_3))=\tfrac18(x_1+1)(x_2+1)(x_3+1)\qquad\mbox{if }a_2(P(x_1,x_2,x_3))=0.
\end{equation}

\section{The six families}\label{sec:families}

\subsection{The families}
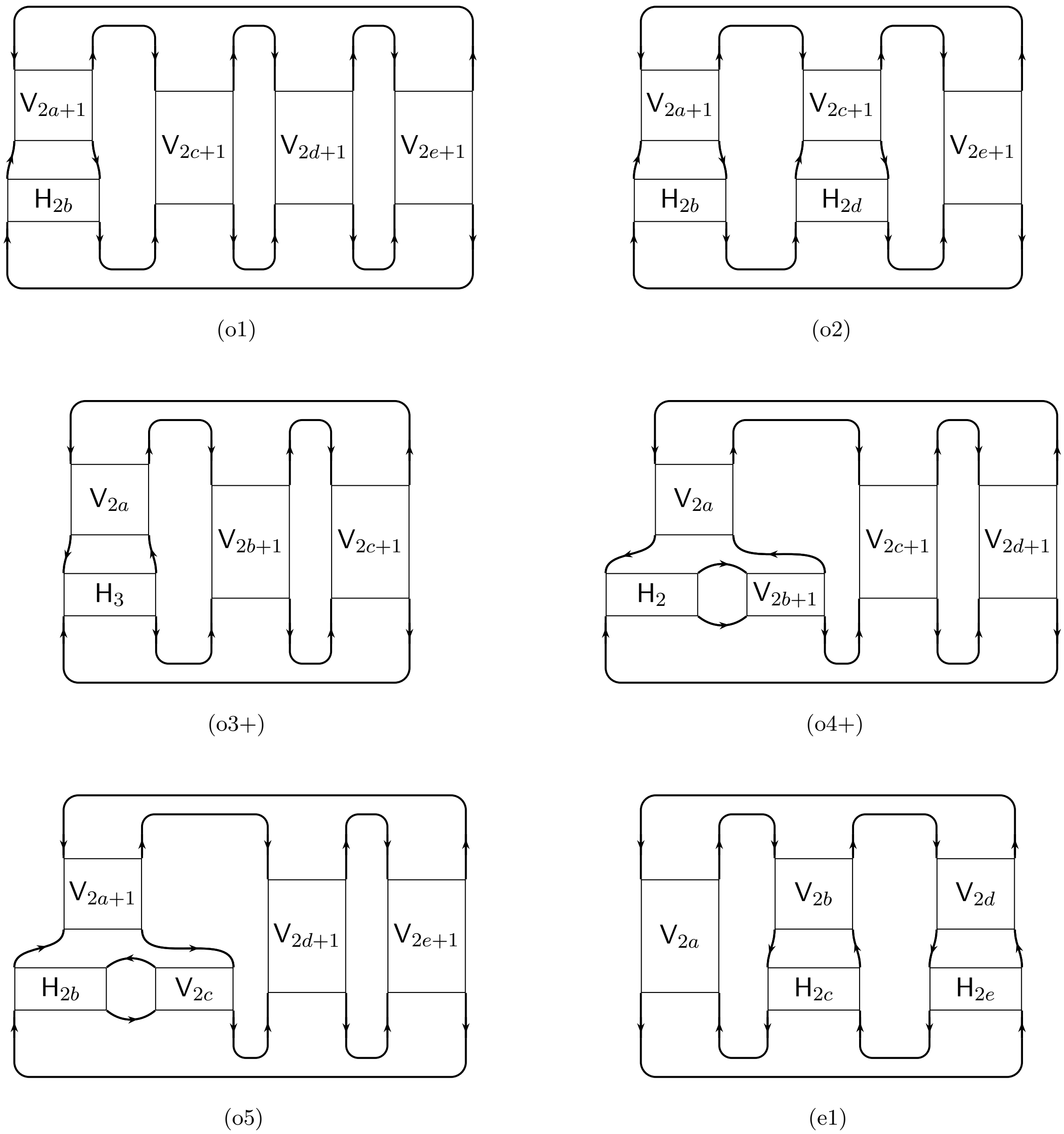
\begin{figure}[tp]
\centering
\begin{tikzpicture}[scale=1.0, vb/.append style={minimum width=1.1cm, font=\normalsize}, hb/.append style={minimum width=1.3cm, font=\normalsize}]
  \begin{scope}
  \tgVH{A}{0}{\Vb_{2a{+}1}}{\Hb_{2b}}\tgV{B}{2.0}{\Vb_{2c{+}1}}\tgV{C}{3.7}{\Vb_{2d{+}1}}\tgV{D}{5.4}{\Vb_{2e{+}1}}
  \closure{A}{D}{A/B,B/C,C/D}\node[font=\footnotesize] at (2.6,-2.6) {(o1)};
  \oWE{A}\oWE{B}\oWE{C}\oWE{D}
  \draw[strand] (Av.south east) to[out=-90,in=90] node[mrk]{\arrowtip} (Ah.north east); \draw[strand] (Ah.north west) to[out=90,in=-90] node[mrk]{\arrowtip} (Av.south west);
  \end{scope}
  \begin{scope}[xshift=8.9cm]
  \tgVH{A}{0}{\Vb_{2a{+}1}}{\Hb_{2b}}\tgVH{B}{2.3}{\Vb_{2c{+}1}}{\Hb_{2d}}\tgV{C}{4.3}{\Vb_{2e{+}1}}
  \closure{A}{C}{A/B,B/C}\node[font=\footnotesize] at (2.15,-2.6) {(o2)};
  \oWE{A}\oWE{B}\oWE{C}
  \foreach \t in {A,B} {\draw[strand] (\t v.south east) to[out=-90,in=90] node[mrk]{\arrowtip} (\t h.north east);
    \draw[strand] (\t h.north west) to[out=90,in=-90] node[mrk]{\arrowtip} (\t v.south west);}
  \end{scope}
  \begin{scope}[xshift=0.8cm, yshift=-5.6cm]
  \tgVH{A}{0}{\Vb_{2a}}{\Hb_{3}}\tgV{B}{2.0}{\Vb_{2b{+}1}}\tgV{C}{3.7}{\Vb_{2c{+}1}}
  \closure{A}{C}{A/B,B/C}\node[font=\footnotesize] at (1.8,-2.6) {(o3$+$)};
  \oWE{A}\oWE{B}\oWE{C}
  \draw[strand] (Av.south west) to[out=-90,in=90] node[mrk]{\arrowtip} (Ah.north west); \draw[strand] (Ah.north east) to[out=90,in=-90] node[mrk]{\arrowtip} (Av.south east);
  \end{scope}
  \begin{scope}[xshift=8.9cm, yshift=-5.6cm]
  \tgVHV{A}{0.2}{\Vb_{2a}}{\Hb_{2}}{\Vb_{2b{+}1}}\tgV{B}{3.1}{\Vb_{2c{+}1}}\tgV{C}{4.8}{\Vb_{2d{+}1}}
  \closure{A}{C}{A/B,B/C}\node[font=\footnotesize] at (2.2,-2.6) {(o4$+$)};
  \oWE{A}\oWE{B}\oWE{C}
  \draw[strand] (Av.south west) to[out=-90,in=90] node[mrk]{\arrowtip} (Ah.north west); \draw[strand] (Aw.north east) to[out=90,in=-90] node[mrk]{\arrowtip} (Av.south east);
  \draw[strand] (Ah.north east) to[out=40,in=140] node[mrk]{\arrowtip} (Aw.north west); \draw[strand] (Ah.south east) to[out=-40,in=-140] node[mrk]{\arrowtip} (Aw.south west);
  \end{scope}
  \begin{scope}[xshift=0.5cm, yshift=-11.2cm]
  \tgVHV{A}{0.2}{\Vb_{2a{+}1}}{\Hb_{2b}}{\Vb_{2c}}\tgV{B}{3.1}{\Vb_{2d{+}1}}\tgV{C}{4.8}{\Vb_{2e{+}1}}
  \closure{A}{C}{A/B,B/C}\node[font=\footnotesize] at (2.2,-2.6) {(o5)};
  \oWE{A}\oWE{B}\oWE{C}
  \draw[strand] (Av.south east) to[out=-90,in=90] node[mrk]{\arrowtip} (Aw.north east); \draw[strand] (Ah.north west) to[out=90,in=-90] node[mrk]{\arrowtip} (Av.south west);
  \draw[strand] (Aw.north west) to[out=140,in=40] node[mrk]{\arrowtip} (Ah.north east); \draw[strand] (Ah.south east) to[out=-40,in=-140] node[mrk]{\arrowtip} (Aw.south west);
  \end{scope}
  \begin{scope}[xshift=8.9cm, yshift=-11.2cm]
  \tgV{A}{0}{\Vb_{2a}}\tgVH{B}{1.9}{\Vb_{2b}}{\Hb_{2c}}\tgVH{C}{4.2}{\Vb_{2d}}{\Hb_{2e}}
  \closure{A}{C}{A/B,B/C}\node[font=\footnotesize] at (2.1,-2.6) {(e1)};
  \oNS{A}\oNS{B}\oNS{C}
  \foreach \t in {B,C} {\draw[strand] (\t v.south west) to[out=-90,in=90] node[mrk]{\arrowtip} (\t h.north west);
    \draw[strand] (\t h.north east) to[out=90,in=-90] node[mrk]{\arrowtip} (\t v.south east);}
  \end{scope}
\end{tikzpicture}
\caption{The six families as numerator closures $N(R_1+\dots+R_k)$, oriented as in Lemma~\ref{lem:orient}.
A vertical box is antiparallel exactly when one of its two top ends carries an
incoming and the other an outgoing arrow; a horizontal box, the same for its two left ends.}
\label{fig:families}
\end{figure}

Following \cite{IJ}, we write $M(R_1,\dots,R_k)=N(R_1+\dots+R_k)$, where the rational tangle $[x_1,\dots,x_l]$ has fraction
$1/\big(x_1-1/(x_2-\cdots-1/x_l)\big)$. As diagrams,
\begin{align*}
[x]&=\Vb_x,\\
[x,y]&=\Vb_x*\Hb_y,\\
[x,y,w]&=\Vb_x*(\Hb_y+\Vb_w),
\end{align*}
by the rules for fractions in Section~\ref{sec:boxes}. Ichihara and Jong \cite[Theorem 1.3]{IJ}, using the two-bridge
case \cite{IJMS} and the pretzel case \cite{StipsiczSzabo}, proved that a non-trivial Montesinos knot with a purely
cosmetic pair of surgeries is one of the following:
\begin{itemize}
\item[(o1)] $M([2a+1,2b],[2c+1],[2d+1],[2e+1])$, with $a,b,c,d\ne0$ and $a,c,d\ne-1$ ($e\in\Z$ arbitrary);
\item[(o2)] $M([2a+1,2b],[2c+1,2d],[2e+1])$, with $a,b,c,d,e\ne0$ and $a,c,e\ne-1$;
\item[(o3$\pm$)] $M([2a,\pm3],[2b+1],[2c+1])$, with $a,b,c\ne0$ and $b,c\ne-1$;
\item[(o4$\pm$)] $M([2a,\pm2,2b+1],[2c+1],[2d+1])$, with $a,b,c,d\ne0$ and $b,c,d\ne-1$;
\item[(o5)] $M([2a+1,2b,2c],[2d+1],[2e+1])$, with $a,b,c,d,e\ne0$ and $a,d,e\ne-1$;
\item[(e1)] $M([2a],[2b,2c],[2d,2e])$, with $a,b,c,d,e\ne0$.
\end{itemize}
In \cite[Theorem 1.3]{IJ} the tangles are given by their fractions; for instance $[2a+1,2b]$ has fraction $\frac{2b}{4ab+2b-1}$.
In (o1), $e\in\{0,-1\}$ gives the family (o1$'$) of \cite[Proposition 3.1]{IJ}. Mirroring changes every box $\Vb_m$, $\Hb_m$ into $\Vb_{-m}$, $\Hb_{-m}$. So the mirror image of a knot in
(o1), (o2), (o5) or (e1) lies in the same family, with each parameter $x$ of an even box replaced by $-x$ and each
parameter $x$ of an odd box by $-x-1$. The mirror image of (o3$-$) with parameters $(a,b,c)$ is (o3$+$) with
parameters $(-a,-b-1,-c-1)$, and that of (o4$-$) with $(a,b,c,d)$ is (o4$+$) with $(-a,-b-1,-c-1,-d-1)$. All these
maps preserve the parameter restrictions. Since all our obstructions are mirror invariant, it
suffices to treat (o3$+$) and (o4$+$). The six
families are drawn in Figure~\ref{fig:families}. We write $p=2a+1$ and, in (o2),
\begin{align*}
q&=2c+1,\\
r&=2e+1,\\
s&=c+e+1=\tfrac12(q+r).
\end{align*}

\subsection{Orientations and signs}

\begin{lemma}\label{lem:orient}
Orient the diagrams of Figure~\ref{fig:families} by the arrows shown. This is an orientation of the knot, every box
labelled by a parameter is antiparallel, and the fixed boxes $\Hb_3$ of (o3$+$) and $\Hb_2$ of (o4$+$) are
parallel, with both strands running from left to right. So every crossing of a parameter box $\Vb_m$ or $\Hb_m$ has sign
$\sgn(m)$, and the fixed crossings are negative.
\end{lemma}

\begin{proof}
Read off from the figure, using that $\Vb_x$ joins NW to SW for even $x$ and to SE for odd $x$, and $\Hb_y$ joins
NW to NE for even $y$ and to SE for odd $y$. The signs are given by Lemma~\ref{lem:twistsign}.
\end{proof}

\subsection{The families as twist families}

We first identify the links that arise by twisting, and then compute their Conway coefficients. Two of the resolutions
contain a fixed horizontal box capped from above. If $\Hb_m$ is parallel (automatic for odd $m$, as the cap joins its two strands), then for any tangle $R$
\[
N\big((0*\Hb_m)+R\big)=N(R)\,\#\,T(2,-m),
\]
the connected sum taken along the strand through the bottom of $\Hb_m$. Indeed, the lower arc of $0$ caps the top
of $\Hb_m$, so a circle around this arc and $\Hb_m$ meets the link in the two bottom ends of $\Hb_m$, and joining
these ends closes $\Hb_m$ to $T(2,\pm m)$; as the box is parallel, its crossings have sign $-\sgn(m)$ by
Lemma~\ref{lem:twistsign}.

\begin{proposition}\label{prop:fam}
Each family is a family $K_n$ as in Lemma~\ref{lem:box}, in the parameter $n$ and with the knot $K_0$ and resolution
$L$ listed below. All pretzel links carry the pretzel orientation.
The components of $L$ are unknots, except in (o3$+$), where they are an unknot and $T(2,-3)$.
\begin{itemize}
\item[(o1)] $n=b$, $K_0=P(2c+1,2d+1,2e+1)$ and $L=P(p,2c+1,2d+1,2e+1)$.
\item[(o2)] $n=b$, $K_0=N(\Vb_q*\Hb_{2d}+\Vb_r)$ and $L=N(\Vb_p+\Vb_q*\Hb_{2d}+\Vb_r)$. Both are families in $d$: $K_0$ is
  the unknot at $d=0$ and has resolution $P(q,r)$, and $L$ is $P(p,r)$ at $d=0$ and has resolution the knot
  $P(p,q,r)$.
\item[(o3$+$)] $n=a$, $K_0=P(-1,-1,-1,{2b+1},{2c+1})$ and $L=P(2b+1,2c+1)\#T(2,-3)$.
\item[(o4$+$)] $n=b$, $K_0=P(2a-1,2c+1,2d+1)$, and $L=N(\Vb_{2a}*\Hb_2+\Vb_{2c+1}+\Vb_{2d+1})$ is a family in $a$ that
  is $P(-1,-1,2c+1,2d+1)$ at $a=0$ and has resolution the three-component link $P(2c+1,2d+1)\#T(2,-2)$.
\item[(o5)] $n=c$, $K_0=P(p,2d+1,2e+1)$, and $L$ is a family of two-component links in $b$ that is
  $P(2d+1,2e+1)$ at $b=0$ and has resolution $K_0$.
\item[(e1)] $n=a$, $K_0=N(\infty+\Vb_{2b}*\Hb_{2c})\#N(\infty+\Vb_{2d}*\Hb_{2e})$ and
  $L=N(\Vb_{2b}*\Hb_{2c}+\Vb_{2d}*\Hb_{2e})$. The first summand of $K_0$ is a family in $c$ that is the unknot at
  $c=0$ and has resolution $P(0,2b)$; similarly for the second.
\end{itemize}
\end{proposition}

\begin{proof}
Apply Lemma~\ref{lem:box}, with the orientations of Lemma~\ref{lem:orient}, to the box containing $n$ (we say that we
\emph{expand} this box), and identify the resulting links with the tangle rules of Section~\ref{sec:boxes}. Orientations are
inherited, so every parameter box not yet expanded stays antiparallel. Hence every pretzel link that arises carries the
pretzel orientation up to global reversal, which changes none of the invariants used; for the columns that come from
fixed boxes, see (o3$+$).

(o2) We give this case in full, as it is the one that survives the elimination. The knot is
$N(\Vb_p*\Hb_{2b}+\Vb_q*\Hb_{2d}+\Vb_r)$. Expand $\Hb_{2b}$. At $b=0$ the first tangle is $\Vb_p*0=0$. The resolution
replaces $\Hb_{2b}$ by $\infty$, and $\Vb_p*\infty=\Vb_p$. This gives $K_0$ and $L$
as stated. Now expand $\Hb_{2d}$ in both links, in the same way. In $K_0$, setting $d=0$ gives $N(\Vb_r)$, an unknot, and the
resolution is $N(\Vb_q+\Vb_r)=P(q,r)$. In $L$, setting $d=0$ gives $N(\Vb_p+\Vb_r)=P(p,r)$, and the resolution is
$N(\Vb_p+\Vb_q+\Vb_r)=P(p,q,r)$.

(o1) Expand $\Hb_{2b}$ as in (o2).

(o3$+$) Expand $\Vb_{2a}$. At $a=0$, $\Vb_0*\Hb_3=\Hb_3=\Vb_{-1}+\Vb_{-1}+\Vb_{-1}$ (antiparallel columns,
since both strands of $\Hb_3$ run from left to right), so we get $P(-1,-1,-1,{2b+1},{2c+1})$. The resolution gives the fixed box $\Hb_3$ capped from above, so by the capping identity the
link is $P(2b+1,2c+1)\#T(2,-3)$.

(o4$+$) Expand $\Vb_{2b+1}$. At $b=0$ the first tangle is $[2a,2,1]=1/(2a-1)=\Vb_{2a-1}$. The
resolution gives $\Vb_{2a}*\Hb_{2}$, the tangle $[2a,2]$. In $L$ we expand its box $\Vb_{2a}$. At $a=0$ this is
$P(-1,-1,2c+1,2d+1)$, as in (o3$+$), and the resolution gives the fixed box $\Hb_2$ capped from above, which is parallel by
Lemma~\ref{lem:orient}. So the link is $P(2c+1,2d+1)\#T(2,-2)$ by the capping identity.

(o5) Expand $\Vb_{2c}$. At $c=0$, $\Hb_{2b}+\infty=\infty$, so the first tangle is $\Vb_{p}$. The resolution
gives $\Vb_{p}*\Hb_{2b}$, whose box we expand as in (o2).

(e1) Write $R_2=\Vb_{2b}*\Hb_{2c}$ and $R_3=\Vb_{2d}*\Hb_{2e}$, and expand $\Vb_{2a}$. At $a=0$ the box is the tangle
$\infty$, so $K_0=N(\infty+R_2+R_3)=N(\infty+R_2)\#N(\infty+R_3)$;
the resolution gives the tangle $0$, so $L=N(R_2+R_3)$. In $N(\infty+R_2)$ expand $\Hb_{2c}$: at
$c=0$, $\Vb_{2b}*0=0$ and $N(\infty+0)=N(\infty)$ is an unknot, and the resolution gives
$N(\infty+\Vb_{2b}*\infty)=N(\Vb_0+\Vb_{2b})=P(0,2b)$.

\emph{Components of $L$.} In (o1), $L$ is a four-column pretzel link with odd entries. In (o2) and (o5), $L$ is a
family of two-component links whose resolution is a knot, so its components are those of a two-column pretzel link
(Corollary~\ref{cor:box}(3)). In these cases they are unknots by Proposition~\ref{prop:pretzel}(3). In (e1), $L$ is a
two-bridge link, so its components are unknots. In (o3$+$) the connected sum ties $T(2,-3)$ into one of the two
unknotted components of $P(2b+1,2c+1)$.

In (o4$+$), one component of $L$ consists of the bottom strand of $\Hb_2$ and one strand of each odd column, so it has no
self-crossings. The other crosses itself only in $\Vb_{2a}$, whose bottom ends are joined by the top strand of $\Hb_2$;
Reidemeister I moves remove these crossings. So both are unknots.
\end{proof}

\pagebreak[3]
\begin{proposition}\label{prop:conway}
With $n$, $K_0$ and $L$ as in Proposition~\ref{prop:fam}, the Conway coefficients are
\begin{center}
\renewcommand{\arraystretch}{1.25}
\begin{tabular}{llllll}
 & $n$ & $a_2(K_0)$ & $a_4(K_0)$ & $\lambda(L)$ & $a_3(L)$\\\hline
\textup{(o1)} & $b$ & $\frac14(E_2+1)$ & $0$ & $\frac12(p+E_1)$ & $\frac18(p+E_1+pE_2+E_3)$\\
\textup{(o2)} & $b$ & $ds$ & $0$ & $a+d+e+1$ & $d\,a_2(P(p,q,r))$\\
\textup{(o3$+$)} & $a$ & $bc-b-c$ & $bc$ & $b+c+1$ & $b+c+1$\\
\textup{(o4$+$)} & $b$ & $ac+ad+a+cd$ & $0$ & $c+d$ & $-a_2(K_0)$\\
\textup{(o5)} & $c$ & $a(d+e+1)+(d+1)(e+1)$ & $0$ & $b+d+e+1$ & $b\,a_2(K_0)$\\
\textup{(e1)} & $a$ & $bc+de$ & $bcde$ & $c+e$ & $ce(b+d)$
\end{tabular}
\end{center}
where in (o1) $E_j=E_j(2c+1,2d+1,2e+1)$.
\end{proposition}

\begin{proof}
By Lemma~\ref{lem:box}, $\nab_{K_n}=\nab_{K_0}+nz\nab_L$, and the same applies to $K_0$ and $L$ when these are
themselves twist families. For example, in (o2) Proposition~\ref{prop:pretzel}(2) gives
\begin{align*}
\nab_{K_0}&=1+dz\nab_{P(q,r)}=1+dsz^2,\\
\nab_L&=\nab_{P(p,r)}+dz\nab_{P(p,q,r)}=(a+e+1)z+dz\big(1+a_2(P(p,q,r))z^2\big),
\end{align*}
where $a_2(P(p,q,r))=\frac14(pq+qr+rp+1)$. The other entries follow in the same way from
Proposition~\ref{prop:pretzel}, $\nab_{T(2,-3)}=1+z^2$ and $\nab_{T(2,-2)}=-z$, except $\lambda(L)$ and $a_3(L)$ in
(e1). For these, expand instead $\Hb_{2c}$ and $\Hb_{2e}$ in (e1), as in (o2): at $c=e=0$ the knot is $N(\Vb_{2a})$, an
unknot, and the resolutions are $P(2a,2b)$, $P(2a,2d)$ and $P(2a,2b,2d)$, so Proposition~\ref{prop:pretzel}(1) gives
\[
\nab_K=1+c(a+b)z^2+e(a+d)z^2+ce(ab+ad+bd)z^4 .
\]
Comparing with $\nab_{K_0}+az\nab_L$ and $\nab_{K_0}=(1+bcz^2)(1+dez^2)$ gives $\nab_L=(c+e)z+ce(b+d)z^3$.
\end{proof}

\section{Elimination}\label{sec:elim}

By Theorem~\ref{thm:obstructions}, a knot with a purely cosmetic pair satisfies $a_2=a_4=0$ and $J=j_4=0$. We solve these
equations in each family.

\begin{proposition}\label{prop:elim}
Let $K$ be a knot in one of the families with $a_2=a_4=J=0$.
\begin{enumerate}
\item $K$ is not in (o3$\pm$), (o4$\pm$) or (o5).
\item If $K$ is in (o1) or (e1), then $j_4(K)\neq0$.
\item If $K$ is in (o2), then its parameters satisfy the three equations
\begin{align}
b&=-d,\notag\\
a&=c-d,\notag\\
pq+qr+rp&=-1.\label{eq:C}\tag{$\ddagger\ddagger$}
\end{align}
Conversely, every (o2) knot satisfying these equations has $a_2=a_4=J=0$ and $s\neq0$.
\end{enumerate}
We write $\mathcal C$ for the subfamily of (o2) given by these three equations.
\end{proposition}

\begin{proof}
Let $K=K_n$, with $n$, $K_0$ and $L$ as in Proposition~\ref{prop:fam}, and write $\lambda=\lambda(L)$. In every family
$n\ne0$. We use the following formulas. By Corollary~\ref{cor:box}(1),
\begin{align*}
a_2(K)&=a_2(K_0)+n\lambda,\\
a_4(K)&=a_4(K_0)+n\,a_3(L),
\end{align*}
where the values on the right are listed in Proposition~\ref{prop:conway}. Outside (o3$+$) the components of $L$ are
unknots, so by Corollary~\ref{cor:box}(2)
\begin{equation}
J(K)=J(K_0)+n\lambda(\lambda-n)\qquad\mbox{if }a_2(K)=0,\tag{\ref{eq:Jzero}}
\end{equation}
and
\begin{equation}
j_4(K)=j_4(K_0)-3n\,a_3(L)+\Phi(-n,\lambda)-\tfrac14n\lambda\qquad\mbox{if }a_2(K)=J(K)=0,\tag{\ref{eq:jfour}}
\end{equation}
where $\Phi(x,y)=xy(2x^2+3xy+2y^2)$. Finally, for a pretzel knot with three odd columns,
\begin{equation}
J(P(x_1,x_2,x_3))=\tfrac18(x_1+1)(x_2+1)(x_3+1)\qquad\mbox{if }a_2(P(x_1,x_2,x_3))=0.\tag{\ref{eq:JP}}
\end{equation}
Parameters are \emph{excluded} if they violate the restrictions of Section~\ref{sec:families}. By mirror symmetry we may take
(o3$+$) and (o4$+$). We treat (o2) last.

\medskip\noindent\textbf{Family (o3$+$).} Here $n=a$ and
\begin{align*}
a_2(K)&=bc-b-c+a\lambda,\\
a_4(K)&=bc+a\lambda,\\
\lambda&=b+c+1.
\end{align*}
Subtracting, $a_2(K)=a_4(K)=0$ gives $c=-b$. So $\lambda=1$, and $a_2(K)=a-b^2$ gives $a=b^2$. Now
$K_0=P(-1,-1,-1,2b+1,1-2b)$ has $E_1=-1$, $E_2=-2-4b^2$ and
$E_3=2+12b^2$, so $J(K_0)=2b^2$ by Proposition~\ref{prop:pretzel}(3). One component of $L$ is $T(2,-3)$, so
\eqref{eq:Jzero} does not apply. Instead, Corollary~\ref{cor:links} gives $\mu(L)=\lambda^2-2a_2(T(2,-3))=-1$, and
Corollary~\ref{cor:box}(1) gives
\[
J(K)=J(K_0)+a\big(\mu(L)-a\lambda\big)=-b^2(b^2-1).
\]
So $b\in\{0,\pm1\}$, and all three are excluded ($b=1$ gives $c=-1$).

\medskip\noindent\textbf{Family (o4$+$).} Here $n=b$, $a_4(K_0)=0$ and $a_3(L)=-a_2(K_0)$, so $a_4(K)=-b\,a_2(K_0)$. As
$b\neq0$, $a_4(K)=0$ gives $a_2(K_0)=0$. Then $a_2(K)=0$ gives $\lambda=0$, and \eqref{eq:Jzero} gives $J(K)=J(K_0)$.
Since $K_0=P(2a-1,2c+1,2d+1)$, \eqref{eq:JP} gives
\[
J(K)=a(c+1)(d+1),
\]
which is non-zero by the parameter restrictions.

\medskip\noindent\textbf{Family (o5).} Here $n=c$, $a_4(K_0)=0$ and $a_3(L)=b\,a_2(K_0)$, so $a_4(K)=bc\,a_2(K_0)$ with
$b,c\neq0$. As in (o4$+$), $a_2(K_0)=\lambda=0$ and $J(K)=J(K_0)$. Since $K_0=P(p,2d+1,2e+1)$, \eqref{eq:JP} gives
\[
J(K)=(a+1)(d+1)(e+1),
\]
which is non-zero by the parameter restrictions.

\medskip\noindent\textbf{Family (o1).} Here $n=b$ and $K_0=P(2c+1,2d+1,2e+1)$. Let $E_j=E_j(2c+1,2d+1,2e+1)$ and
$\alpha=a_2(K_0)$, so that
\begin{align*}
\alpha&=\tfrac14(E_2+1),\\
\lambda&=\tfrac12(p+E_1),\\
a_3(L)&=\tfrac18(p+E_1+pE_2+E_3).
\end{align*}
Since $a_4(K)=b\,a_3(L)$, $a_4(K)=0$ gives $E_3=-p-E_1-pE_2$, and Proposition~\ref{prop:pretzel}(3) gives
\[
J(K_0)=\tfrac18(E_1-p)(E_2+1)=(\lambda-p)\alpha.
\]
Also $a_2(K)=0$ gives $\alpha=-b\lambda$, so \eqref{eq:Jzero} gives
\[
J(K)=(\lambda-p)\alpha+b\lambda(\lambda-b)=b\lambda(p-b).
\]
So $\lambda=0$ or $b=p$.

If $\lambda=0$, then $\alpha=0$, so $E_1=-p$, $E_2=-1$ and $E_3=p$. Hence $2c+1,2d+1,2e+1$ are
the roots of $(y+p)(y^2-1)$, and at least one of $2c+1$, $2d+1$ is $\pm1$, which is excluded.

If $\lambda\neq0$, then $b=p$ and $\alpha=-p\lambda$. The formula for $j_4$ in Proposition~\ref{prop:pretzel}(3), with
$E_1=2\lambda-p$ and $J(K_0)=(\lambda-p)\alpha$, gives
\[
j_4(K_0)=2p\lambda^3-3p^2\lambda^2+\tfrac32p^3\lambda+\tfrac34p\lambda .
\]
As $a_3(L)=0$, \eqref{eq:jfour} gives
\[
j_4(K)=j_4(K_0)+\Phi(-p,\lambda)-\tfrac14p\lambda=-\tfrac12p(p^2-1)\lambda.
\]
This is non-zero, since $a\ne0,-1$ gives $|p|\ge3$.

\medskip\noindent\textbf{Family (e1).} Here $n=a$. By Proposition~\ref{prop:conway},
\begin{align*}
a_2(K)&=c(a+b)+e(a+d),\\
a_4(K)&=ce(ab+ad+bd).
\end{align*}
We first parametrise the solutions of $a_2(K)=a_4(K)=0$. The second equation determines $a$ from $b$ and $d$, and the
first then determines the ratio of $c$ and $e$. Put
\begin{align*}
u&=b+d,\\
v&=b-d.
\end{align*}
Since $ab+ad+bd=0$, we have $u\neq0$ (else $ab+ad+bd=-d^2$) and $a=-bd/u$. Then
$a_2(K)=(b^2c+d^2e)/u$, so $c=wd^2$ and $e=-wb^2$ for some $w\in\Q$, $w\ne0$, and $\lambda=c+e=-wuv$.

Next we compute $J(K_0)$ and $j_4(K_0)$. The first summand of $K_0$ is a family in $c$
that is the unknot at $c=0$. Its resolution $P(0,2b)$ has unknotted components, and
$\nab_{P(0,2b)}=bz$ by Proposition~\ref{prop:pretzel}(1). So
Corollary~\ref{cor:box}(2) gives it $J=bc(b+c)$ and $j_4=-\Phi(b,c)-\frac14bc$; similarly for the second. Since $V$ is
multiplicative under connected sum and $a_2=bc$ and $a_2=de$ for the two summands, we get
\begin{align*}
J(K_0)&=bc(b+c)+de(d+e),\\
j_4(K_0)&=-\Phi(b,c)-\Phi(d,e)+9bcde-\tfrac14(bc+de).
\end{align*}
By \eqref{eq:Jzero},
\[
J(K)=bd(b^3+d^3)w^2+a\lambda(\lambda-a)=\frac{b^2d^2w}{u}\,(u^2w+v),
\]
so $w=-v/u^2$, and $v\neq0$. In \eqref{eq:jfour} the terms with $\frac14$ add up to $-\frac14a_2(K)=0$, so
\[
j_4(K)=\Phi(-a,\lambda)-\Phi(b,c)-\Phi(d,e)+9bcde-3a\,a_3(L).
\]
Now substitute $a_3(L)=ceu$ and
\begin{align*}
a&=-bd/u,\\
c&=-d^2v/u^2,\\
e&=b^2v/u^2,\\
\lambda&=v^2/u.
\end{align*}
This gives
\[
j_4(K)=-\frac{2b^3d^3v^2}{u^6}\,(4u^2+v^2)\neq0.
\]

\medskip\noindent\textbf{Family (o2).} Here $n=b$ and
\begin{align*}
a_2(K)&=ds+b\lambda,\\
a_4(K)&=\tfrac14bd(pq+qr+rp+1),\\
\lambda&=a+d+e+1.
\end{align*}
Since $b,d\ne0$, $a_4(K)=0$ is equivalent to \eqref{eq:C}. If $s=0$, then $r=-q$ and \eqref{eq:C} gives $q^2=1$, which
is excluded. So $s\neq0$.

$K_0$ is a family in $d$ that is the unknot at $d=0$ and has resolution $P(q,r)$, where $\lambda(P(q,r))=s$. So
Corollary~\ref{cor:box}(2) gives $J(K_0)=ds(d+s)$. If $a_2(K)=0$, then $b\lambda=-ds$, and \eqref{eq:Jzero} gives
\[
J(K)=ds(d+s)+b\lambda(\lambda-b)=ds(d+s-\lambda+b)=ds(b+c-a).
\]
So $J(K)=0$ gives $a=b+c$. Then $\lambda=s+b+d$ and
\[
a_2(K)=ds+b(s+b+d)=(b+d)(b+s).
\]
If $b=-s$, then $a=c-s=-(e+1)$, so $p=-r$ and \eqref{eq:C} gives $r^2=1$, which is excluded. So $b=-d$ and $a=c-d$.

Conversely, if the three equations hold, then $a=b+c$, so $a_2(K)=(b+d)(b+s)=0$. Then $J(K)=ds(b+c-a)=0$, and $a_4(K)=0$ and
$s\ne0$ by \eqref{eq:C}.
\end{proof}

\begin{remark}\label{rem:j4needed}
The obstruction $j_4$ is needed in (o1) and (e1). In (o1) the knot with parameters
$(a,b,c,d,e)=(49,99,-45,-22,20)$ has $b=p$, $\lambda=4$, $a_2=a_4=J=0$ and $j_4=-1940400$. In (e1), $(b,d)=(-1,2)$
gives $(a,b,c,d,e)=(2,-1,12,2,-3)$, with $a_2=a_4=J=0$ and $j_4=1872$.
\end{remark}

\section{The subfamily \texorpdfstring{$\mathcal C$}{C}}\label{sec:tau}

By Proposition~\ref{prop:elim}(3), $\mathcal C$ consists of the (o2) knots with $a_2=a_4=J=0$.
The obstruction $j_4$ gives nothing more. Indeed, on $\mathcal C$ we have $b=-d$, $\lambda(L)=a+d+e+1=s$
and $a_3(L)=0$, so Corollary~\ref{cor:box}(2) gives $j_4(K_0)=-\Phi(d,s)-\frac14ds$ and then
\[
j_4(K)=j_4(K_0)+\Phi(-b,s)-\tfrac14bs=0.
\]
We use $\tau$ instead.

\emph{Strategy.} Let $K\in\mathcal C$ with $s>0$. Since $b=-d\ne0$, one of $b,d$ is at least $1$. Change the other one to
$1$. The new knot bounds a quasipositive surface of genus two, so it has $\tau=2$ (Lemma~\ref{lem:qp}). Changing the
parameter back changes $\tau$ by at most one (Lemma~\ref{lem:window}), so $\tau(K)\ge1$. The case $s<0$ follows by
mirroring.

Write $K(a,b,c,d,e)$ for the (o2) knot with the given parameters.

\begin{lemma}\label{lem:Cparam}
Let $K(a,b,c,d,e)\in\mathcal C$. Then $p+q$, $q+r$ and $r+p$ are non-zero and have the
sign of $s$. The mirror image
$K(-a-1,-b,-c-1,-d,-e-1)$ also lies in $\mathcal C$, and its $s$ has the opposite sign.
\end{lemma}

\begin{proof}
The restrictions $a,c,e\notin\{0,-1\}$ give $|p|,|q|,|r|\ge3$. By \eqref{eq:C}, $pq+qr+rp=-1$. Hence
\begin{align*}
(p+q)(p+r)&=p^2-1>0,\\
(q+p)(q+r)&=q^2-1>0.
\end{align*}
So the three sums are non-zero and have the same sign, which is that of $q+r=2s$.

The parameters of the mirror image are given in Section~\ref{sec:families}. Mirroring changes the signs
of $p,q,r,s$, so it preserves \eqref{eq:C}, and it preserves $b=-d$, $a=c-d$ and the restrictions.
\end{proof}

\subsection{A Murasugi sum}
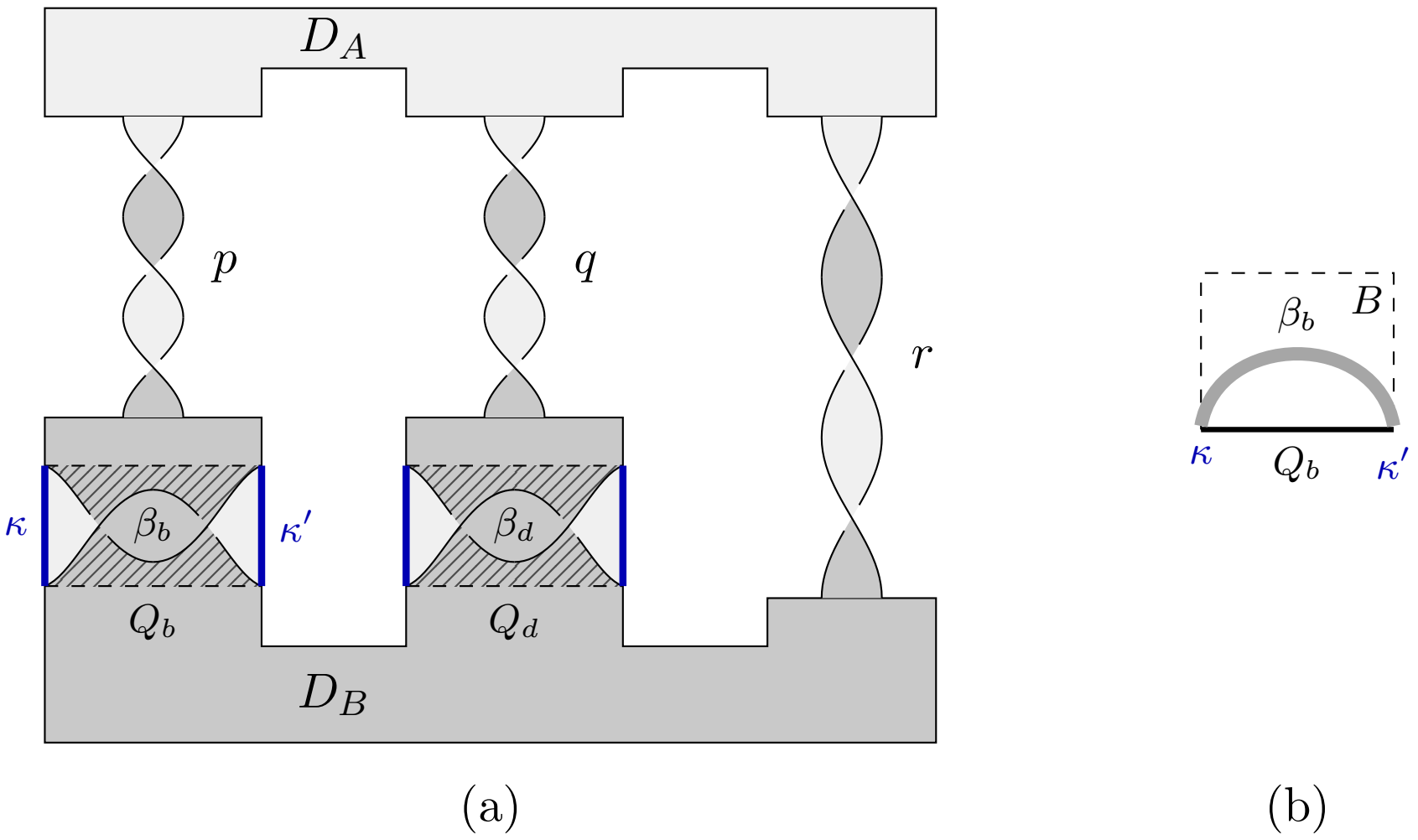
\begin{figure}[ht]
\centering
\colorlet{sideA}{gray!12}\colorlet{sideB}{gray!42}
\newcommand{\vband}[3]{%
  \fill[sideA] plot[domain=0:0.5,samples=12] ({#1-0.25*cos(180*\x)},{#2-#3*\x}) -- plot[domain=0.5:0,samples=12] ({#1+0.25*cos(180*\x)},{#2-#3*\x}) -- cycle;
  \fill[sideB] plot[domain=0.5:1.5,samples=20] ({#1-0.25*cos(180*\x)},{#2-#3*\x}) -- plot[domain=1.5:0.5,samples=20] ({#1+0.25*cos(180*\x)},{#2-#3*\x}) -- cycle;
  \fill[sideA] plot[domain=1.5:2.5,samples=20] ({#1-0.25*cos(180*\x)},{#2-#3*\x}) -- plot[domain=2.5:1.5,samples=20] ({#1+0.25*cos(180*\x)},{#2-#3*\x}) -- cycle;
  \fill[sideB] plot[domain=2.5:3,samples=12] ({#1-0.25*cos(180*\x)},{#2-#3*\x}) -- plot[domain=3:2.5,samples=12] ({#1+0.25*cos(180*\x)},{#2-#3*\x}) -- cycle;
  \foreach \i in {0,1,2} {
    \draw plot[domain=0:0.42,samples=12] ({#1+0.25*cos(180*\x)},{#2-#3*(\i+\x)});
    \draw plot[domain=0.58:1,samples=12] ({#1+0.25*cos(180*\x)},{#2-#3*(\i+\x)});
    \draw plot[domain=0:1,samples=24] ({#1-0.25*cos(180*\x)},{#2-#3*(\i+\x)});}}
\newcommand{\hband}[3]{%
  \fill[sideA] plot[domain=0:0.5,samples=12] ({#1+#3*\x},{#2-(0.5-0.2*sin(90*\x))*cos(180*\x)}) -- plot[domain=0.5:0,samples=12] ({#1+#3*\x},{#2+(0.5-0.2*sin(90*\x))*cos(180*\x)}) -- cycle;
  \fill[sideB] plot[domain=0.5:1.5,samples=20] ({#1+#3*\x},{#2-(0.5-0.2*sin(90*\x))*cos(180*\x)}) -- plot[domain=1.5:0.5,samples=20] ({#1+#3*\x},{#2+(0.5-0.2*sin(90*\x))*cos(180*\x)}) -- cycle;
  \fill[sideA] plot[domain=1.5:2,samples=12] ({#1+#3*\x},{#2-(0.5-0.2*sin(90*\x))*cos(180*\x)}) -- plot[domain=2:1.5,samples=12] ({#1+#3*\x},{#2+(0.5-0.2*sin(90*\x))*cos(180*\x)}) -- cycle;
  \foreach \i in {0,1} {
    \draw plot[domain=0:0.42,samples=12] ({#1+#3*(\i+\x)},{#2+(0.5-0.2*sin(90*(\i+\x)))*cos(180*\x)});
    \draw plot[domain=0.58:1,samples=12] ({#1+#3*(\i+\x)},{#2+(0.5-0.2*sin(90*(\i+\x)))*cos(180*\x)});
    \draw plot[domain=0:1,samples=24] ({#1+#3*(\i+\x)},{#2-(0.5-0.2*sin(90*(\i+\x)))*cos(180*\x)});}}
\begin{tikzpicture}[scale=0.95]
  \draw[fill=sideA] (0,5.4) -- (0,4.5) -- (1.8,4.5) -- (1.8,4.9) -- (3.0,4.9) -- (3.0,4.5) -- (4.8,4.5) -- (4.8,4.9)
     -- (6.0,4.9) -- (6.0,4.5) -- (7.4,4.5) -- (7.4,5.4) -- cycle;
  \draw[fill=sideB] (0,-0.7) -- (0,2.0) -- (1.8,2.0) -- (1.8,0.1) -- (3.0,0.1) -- (3.0,2.0) -- (4.8,2.0) -- (4.8,0.1)
     -- (6.0,0.1) -- (6.0,0.5) -- (7.4,0.5) -- (7.4,-0.7) -- cycle;
  \node at (2.4,5.15) {$D_A$}; \node at (2.4,-0.3) {$D_B$};
  \vband{0.9}{4.5}{0.8333}\vband{3.9}{4.5}{0.8333}\vband{6.7}{4.5}{1.3333}
  \node[right] at (1.25,3.25) {$p$}; \node[right] at (4.25,3.25) {$q$}; \node[right] at (7.05,2.5) {$r$};
  \foreach \xx/\l in {0/b,3/d} {
    \fill[pattern=north east lines, pattern color=black!70] (\xx,0.6) rectangle (\xx+1.8,1.6);
    \draw[dashed] (\xx,0.6) -- (\xx+1.8,0.6) (\xx,1.6) -- (\xx+1.8,1.6);
    \hband{\xx}{1.1}{0.9}
    \draw[line width=1.6pt, blue!70!black] (\xx,0.6) -- (\xx,1.6) (\xx+1.8,0.6) -- (\xx+1.8,1.6);
    \node[font=\footnotesize] at (\xx+0.9,1.1) {$\beta_\l$};
    \node[font=\footnotesize] at (\xx+0.9,0.3) {$Q_\l$};}
  \node[left, font=\footnotesize, blue!70!black] at (0,1.1) {$\kappa$};
  \node[right, font=\footnotesize, blue!70!black] at (1.8,1.1) {$\kappa'$};
  \node at (3.7,-1.25) {(a)};
  \begin{scope}[xshift=9.6cm, yshift=1.9cm]
    \draw[dashed] (0,0) rectangle (1.6,1.3); \node[font=\footnotesize] at (1.38,1.08) {$B$};
    \draw[very thick] (0,0) -- (1.6,0);
    \draw[line width=3pt, gray!70] (0,0.03) to[out=80,in=100, looseness=1.3] (1.6,0.03);
    \node[font=\footnotesize] at (0.8,0.95) {$\beta_b$};
    \node[below, font=\footnotesize] at (0.8,0) {$Q_b$};
    \node[below, font=\footnotesize, blue!70!black] at (0,0) {$\kappa$};
    \node[below, font=\footnotesize, blue!70!black] at (1.6,0) {$\kappa'$};
  \end{scope}
  \node at (10.4,-1.25) {(b)};
\end{tikzpicture}
\caption{(a) The Seifert surface $F$, drawn for $p=q=r=3$ and $b=d=1$; the two shades are its two sides. (b) A schematic section through $Q_b$. The ball $B$
meets the rest of $F$ only in $Q_b$.}
\label{fig:surface}
\end{figure}

Let $K=K(a,b,c,d,e)$ be an (o2) knot. Apply Seifert's algorithm to its diagram in Figure~\ref{fig:families}, oriented as
in Lemma~\ref{lem:orient}. All boxes are antiparallel, so crossings in the columns are smoothed to the tangle $0$, and
crossings in $\Hb_{2b}$ and $\Hb_{2d}$ to $\infty$. This gives two large Seifert circles, bounding disks $D_A$ and $D_B$ in
the plane, and small circles inside the boxes. Place the disks bounded by the small circles of $\Hb_{2b}$ and $\Hb_{2d}$ above $D_B$. The result
is the surface $F$ of Figure~\ref{fig:surface}(a): the pretzel surface $\Sigma_P$ of $P(p,q,r)$, with bands $\beta_b$ and
$\beta_d$ of $2|b|$ and $2|d|$ half twists attached to $D_B$. So $\chi(F)=2-3-2=-3$, and $F$ has genus two.

Let $\kappa,\kappa'\subset\partial D_B$ be the arcs along which $\beta_b$ is attached, and let $Q_b\subset D_B$ be the
rectangle underneath $\beta_b$ with sides $\kappa$ and $\kappa'$ (hatched). Define $Q_d$ in the same way, and put
\begin{align*}
A_b&=\beta_b\cup Q_b,\\
A_d&=\beta_d\cup Q_d.
\end{align*}
These are annuli, since $\beta_b$ and $\beta_d$ have an even number of half twists.

A \emph{Murasugi sum} (here, a plumbing) glues two surfaces along a square, one on each side of a sphere. Precisely, let
$F_1$ and $F_2$ be oriented surfaces in the two balls bounded by a sphere in $S^3$. Suppose that each meets the sphere
exactly in the same square $Q$, with the same orientation, and that the sides of $Q$ lie alternately in $\partial F_1$ and
$\partial F_2$. Then $F_1*F_2=F_1\cup F_2$ is their Murasugi sum along $Q$ \cite{Gabai}. From now on, $*$ has this meaning.

\begin{lemma}\label{lem:murasugi}
$F=(\Sigma_P*A_d)*A_b$ is an iterated Murasugi sum along $Q_d$ and $Q_b$, and the annuli $A_b$ and $A_d$ are unknotted.
\end{lemma}

\begin{proof}
Let $F'=\Sigma_P\cup\beta_d$, so that $F=F'\cup A_b$. The ball $B=Q_b\times[0,1]$ above $Q_b$ contains $A_b$, and
$\beta_b$ meets $\partial B$ only in $\kappa\cup\kappa'$. No part of $F'$ other than $D_B$ projects to $Q_b$, so
$F'\cap B=Q_b$. So $F'$ and $A_b$ lie on opposite sides of the sphere $\partial B$ and meet it exactly in $Q_b$. The sides
$\kappa,\kappa'$ of $Q_b$ lie in $\partial F'$, and the other two in $\partial A_b$. Hence $F=F'*A_b$. The same argument with $Q_d$ gives $F'=\Sigma_P*A_d$.

The core of $A_b$ runs once along $\beta_b$ and returns through $Q_b$, where we can choose it to avoid
the projection of the core of $\beta_b$. So it has a projection without crossings, and it is unknotted. Likewise for
$A_d$.
\end{proof}

\subsection{Framings}
The \emph{Seifert framing} of an oriented curve $\gamma$ on an oriented surface $F$ is
$\operatorname{lk}(\gamma,\gamma^+)$, where $\gamma^+$ is the push-off along the positive normal; it equals
$\operatorname{lk}(\gamma,\gamma')$ for a parallel copy $\gamma'$ of $\gamma$ on $F$. An annulus with unknotted
core of framing $t$ is denoted $A(O,t)$.

If $\gamma$ is the core of an annulus $A$, then $\partial A$, oriented as the boundary of $A$, consists of
parallel copies of $\gamma$ and $-\gamma$ on $A$, so $\gamma$ has Seifert framing $-\operatorname{lk}(\partial A)$.
For example, the positive Hopf link bounds $A(O,-1)$.

The annulus $A_b=\beta_b\cup Q_b$ lies in $F$, so $\partial A_b$ is oriented as $K$ along the two strands of
$\Hb_{2b}$; it consists of these strands joined by the top and bottom sides of $Q_b$.
Its two components cross only at the $2|b|$ crossings of the box, which have sign $\sgn b$
(Lemma~\ref{lem:orient}), so $\operatorname{lk}(\partial A_b)=b$ and the core of $A_b$ has framing $-b$; likewise
$A_d$ has framing $-d$.

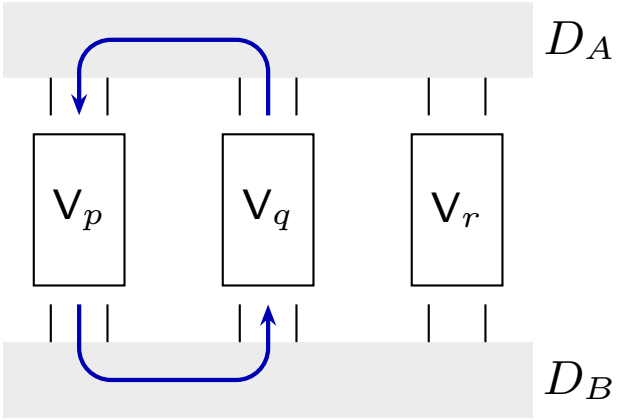
\begin{figure}[ht]
\centering
\begin{tikzpicture}[scale=1.25, >={Stealth[length=4pt]}]
  \fill[gray!15] (-0.2,1.2) rectangle (2.6,1.6); \node[font=\footnotesize] at (2.85,1.4) {$D_A$};
  \fill[gray!15] (-0.2,-0.6) rectangle (2.6,-0.2); \node[font=\footnotesize] at (2.85,-0.4) {$D_B$};
  \foreach \x/\l in {0.2/p, 1.2/q, 2.2/r} {\node[vb, minimum height=1.0cm, minimum width=0.6cm] at (\x,0.5) {$\Vb_\l$};
    \draw (\x-0.15,1.0) -- (\x-0.15,1.2) (\x+0.15,1.0) -- (\x+0.15,1.2) (\x-0.15,0) -- (\x-0.15,-0.2) (\x+0.15,0) -- (\x+0.15,-0.2);}
  \draw[blue!70!black, thick, rounded corners=6pt, ->] (0.2,0) -- (0.2,-0.4) -- (1.2,-0.4) -- (1.2,0);
  \draw[blue!70!black, thick, rounded corners=6pt, ->] (1.2,1.0) -- (1.2,1.4) -- (0.2,1.4) -- (0.2,1.0);
\end{tikzpicture}
\caption{The core of the sub-annulus of $\Sigma_P$ through the $p$- and $q$-bands, with framing $-\frac12(p+q)$.}
\label{fig:framing}
\end{figure}

The sub-annulus of $\Sigma_P$ through the $p$- and $q$-bands has boundary $P(p,q)$, oriented
as $K$ along the columns, that is, with the pretzel orientation (Figure~\ref{fig:framing}). Every crossing joins
its two components and has the sign of its column (Lemma~\ref{lem:twistsign}), so the linking number is
$\frac12(p+q)$ and the core has framing $-\frac12(p+q)$. The same holds for the other two pairs of bands.

\subsection{Quasipositivity}
We follow Rudolph \cite{RudolphPretzels}. A Seifert surface is \emph{quasipositive} if it is obtained from $D^2$ by
positive Hopf plumbings and passage to $\pi_1$-injective subsurfaces \cite[\S3]{RudolphPretzels}. For odd $t_1,t_2,t_3$, $\Sigma(t_1,t_2,t_3)$ denotes the oriented pretzel surface that Rudolph calls $P(t_1,t_2,t_3)$; its sub-annulus through bands $i$ and $j$ is $A(O,(t_i+t_j)/2)$ \cite[\S3]{RudolphPretzels}. His half
twists have the opposite sign to ours. Rudolph proved:
\begin{enumerate}
\item $A(O,t)$ is quasipositive if and only if $t\le-1$ \cite{RudolphAnnuli}, \cite[Lemma 4.1, case $m=0$]{RudolphPretzels};
\item $\Sigma(t_1,t_2,t_3)$ is quasipositive if and only if $t_i+t_j<0$ for all $i<j$
  \cite[Theorem 4.5]{RudolphPretzels};
\item a Murasugi sum of quasipositive surfaces is quasipositive \cite{RudolphPlumbing}, \cite[\S3, Remark (2)]{RudolphPretzels}.
\end{enumerate}
A quasipositive surface is isotopic to a $\pi_1$-injective subsurface of the fibre surface of the positive torus link $T(n,n)$
for some $n$ \cite{RudolphIII}. Let $\sigma_1,\dots,\sigma_{n-1}$ be the standard generators of the braid group, with $\sigma_i$ a
positive crossing. This fibre surface is the canonical surface of the braid closure of
$(\sigma_1\cdots\sigma_{n-1})^n$, so it is a subsurface of that of $(\sigma_1\cdots\sigma_{n-1})^{n+1}$, the fibre
surface of the torus knot $T(n,n+1)$. Hence a knot bounding a quasipositive surface $S$ has $\tau=g(S)$, by \cite[Theorem 4]{Livingston} applied
after pushing $S$ into the interior of that fibre surface; see also \cite{Hedden}.

By the framings above, $A_b\cong A(O,-b)$ and $A_d\cong A(O,-d)$. Also $\Sigma_P=\Sigma(-p,-q,-r)$, since the framings of
the three pairs of bands determine the twists.

\begin{lemma}\label{lem:qp}
Suppose $b,d\ge1$ and $p+q$, $q+r$, $r+p>0$. Then $\tau(K(a,b,c,d,e))=2$.
\end{lemma}

\begin{proof}
By Lemma~\ref{lem:murasugi}, $F=(\Sigma(-p,-q,-r)*A(O,-d))*A(O,-b)$. The three summands are quasipositive by (1) and (2),
so $F$ is quasipositive by (3). Hence $\tau(K)=g(F)=2$.
\end{proof}

\subsection{A genus-one cobordism}
\begin{lemma}\label{lem:window}
Let $(K_n)_{n\in\Z}$ be knots that form a family as in Lemma~\ref{lem:box}. Then, for all $m,n\in\Z$,
\[
|\tau(K_n)-\tau(K_m)|\le1.
\]
\end{lemma}

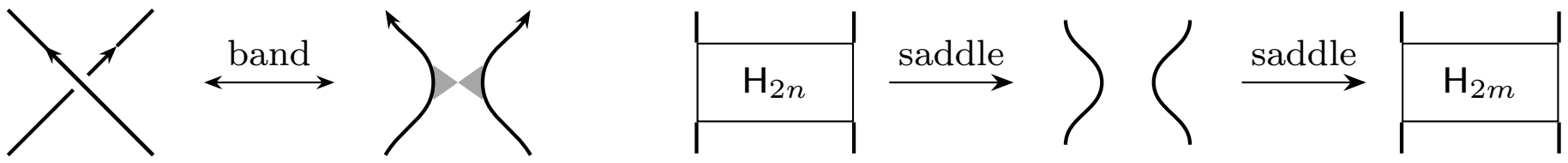
\begin{figure}[ht]
\centering
\begin{tikzpicture}[scale=0.8]
  \begin{scope}[xshift=-7.4cm, yshift=-0.7cm, scale=1.4, >={Stealth[length=4pt]}]
    \draw[strand,->] (0,0) -- (0.75,0.75); \draw[strand] (0.75,0.75) -- (1,1);
    \draw[over] (1,0) -- (0,1); \draw[strand,->] (1,0) -- (0.25,0.75);
    \draw[<->] (1.35,0.5) -- node[above, font=\scriptsize] {band} (2.25,0.5);
    \begin{scope}[xshift=2.6cm]
      \fill[gray!70] (0.33,0.62) -- (0.67,0.38) -- (0.67,0.62) -- (0.33,0.38) -- cycle;
      \draw[strand,->] (0,0) to[out=60,in=-90] (0.33,0.5) to[out=90,in=-60] (0,1);
      \draw[strand,->] (1,0) to[out=120,in=-90] (0.67,0.5) to[out=90,in=-120] (1,1);
    \end{scope}
  \end{scope}
  \node[hb] (h1) at (0,0) {$\Hb_{2n}$};
  \foreach \c in {north west, north east} \draw[strand] (h1.\c) -- ++(0,0.3);
  \foreach \c in {south west, south east} \draw[strand] (h1.\c) -- ++(0,-0.3);
  \draw[-{Stealth[length=5pt]}] (1.1,0) -- node[above, font=\scriptsize] {saddle} (2.3,0);
  \begin{scope}[xshift=3.4cm]
    \draw[strand] (-0.6,0.6) to[out=-90,in=90] (-0.25,0) to[out=-90,in=90] (-0.6,-0.6);
    \draw[strand] (0.6,0.6) to[out=-90,in=90] (0.25,0) to[out=-90,in=90] (0.6,-0.6);
  \end{scope}
  \draw[-{Stealth[length=5pt]}] (4.5,0) -- node[above, font=\scriptsize] {saddle} (5.7,0);
  \node[hb] (h2) at (6.8,0) {$\Hb_{2m}$};
  \foreach \c in {north west, north east} \draw[strand] (h2.\c) -- ++(0,0.3);
  \foreach \c in {south west, south east} \draw[strand] (h2.\c) -- ++(0,-0.3);
\end{tikzpicture}
\caption{Left: a crossing and its oriented resolution differ by a half-twisted band (shaded). Right: the cobordism of
Lemma~\ref{lem:window} for a horizontal box; the rest of the diagram is fixed.}
\label{fig:window}
\end{figure}

\begin{proof}
By Lemma~\ref{lem:box}, $(K_n,K_{n-1},L)$ is a skein triple up to isotopy, and a crossing and its oriented resolution
differ by an oriented saddle (Figure~\ref{fig:window}); so $K_n$ and $K_m$ are each one oriented saddle from $L$.
Stacking the two saddles gives an oriented cobordism $S\subset S^3\times[0,1]$ from $K_n$ to $K_m$ with $\chi(S)=-2$.
It is $K_n\times[0,1]$ with two $1$-handles attached, so it is connected, of genus one. Removing a
neighbourhood of an arc in $S$ joining its ends gives a genus-one surface in $B^4$ bounding $\overline{K_n}\#K_m$,
where $\overline K$ is the reversed mirror image. As $|\tau|\le g_4$ \cite{OSz4ball}, $\tau$ is additive and unchanged by
reversal, and $\tau(\overline K)=-\tau(K)$, we get $|\tau(K_m)-\tau(K_n)|\le1$.
\end{proof}

\begin{theorem}\label{thm:tauC}
Let $K\in\mathcal C$. Then $\tau(K)\ge1$ if $s>0$ and $\tau(K)\le-1$ if $s<0$;
in particular $\tau(K)\neq0$.
\end{theorem}

\begin{proof}
Let $s>0$. By Lemma~\ref{lem:Cparam}, $p+q$, $q+r$, $r+p>0$, and these do not depend on $b,d$. As $b=-d\neq0$, one
of $b,d$ is at least $1$. If $b\ge1$, Lemma~\ref{lem:qp} gives $\tau(K(a,b,c,1,e))=2$ (this knot need not lie in
$\mathcal C$), and $K$ differs from this knot only in the box $\Hb_{2d}$. If $d\ge1$, it gives $\tau(K(a,1,c,d,e))=2$, and
$K$ differs only in $\Hb_{2b}$. These boxes are antiparallel (Lemma~\ref{lem:orient}), so Lemma~\ref{lem:window} gives
$\tau(K)\ge1$. If $s<0$, then by Lemma~\ref{lem:Cparam} $mK$ lies in $\mathcal C$ and has $s>0$, so
$\tau(K)=-\tau(mK)\le-1$.
\end{proof}

\begin{example}\label{ex:tau}
$K(3,5,-2,1,2)$ has $b,d\ge1$ and $(p,q,r)=(7,-3,5)$, so $\tau=2$ by Lemma~\ref{lem:qp}. The knots
$K(3,5,-2,-5,2)$ and $K(3,1,2,-1,-2)$ lie in $\mathcal C$ with $s=1$, so $\tau\ge1$ by Theorem~\ref{thm:tauC}.
Szab\'o's program \cite{SzaboHFK} gives $\tau=2$, $1$ and $1$.
\end{example}

\section{Proof of Theorem~\ref{thm:main}}

Let $K$ be a non-trivial Montesinos knot with a purely cosmetic pair of surgeries. By \cite[Theorem 1.3]{IJ}, $K$
lies in one of the families of Section~\ref{sec:families}. By Theorem~\ref{thm:obstructions}, $K$
satisfies $a_2=a_4=0$, $J=j_4=0$ and $\tau=0$. By
Proposition~\ref{prop:elim}(1),(2), $K$ is in (o2), and by Proposition~\ref{prop:elim}(3), $K\in\mathcal C$. Theorem~\ref{thm:tauC} then gives $\tau(K)\ne0$, which
contradicts Theorem~\ref{thm:obstructions}(2). \qed

\subsection*{Acknowledgements}
This work was carried out with the assistance of Claude Opus 5.5 and Claude Opus 5.6 (Anthropic).

\end{document}